\documentclass[a4paper,12pt]{article}
\usepackage[utf8]{inputenc}
\usepackage[T1]{fontenc}
\usepackage{lmodern}
\usepackage{amsmath,amssymb,amsthm,mathtools}
\usepackage{tikz}
\usepackage{microtype}
\usepackage{lineno}
\usepackage[numbers,sort&compress]{natbib}
\usepackage{hyperref}
\hypersetup{colorlinks=true,
    linkcolor=cyan,
    filecolor=cyan,
    urlcolor=cyan,
    citecolor=cyan,
}

\makeatletter
\renewcommand\section{\@startsection{section}{1}{\z@}%
  {-3.5ex \@plus -1ex \@minus -.2ex}%
  {2.3ex \@plus.2ex}%
  {\normalfont\large\bfseries}}
\makeatother

\title{\Large $r$-Hued Coloring Reconfiguration Graphs for Sparse Graph Classes\thanks{Research supported by National Natural Science Foundation of China (No.~12661072).}}

\author{Li Liu, Baoyindureng Wu\footnote{Corresponding author.
Email: baoywu@163.com (B. Wu).}\\
\small College of Mathematics and System Sciences, Xinjiang University\\
\small Urumqi, Xinjiang 830046, P.R. China}
\date{}

\theoremstyle{plain}
\newtheorem{theorem}{Theorem}[section]

\newtheorem{proposition}[theorem]{Proposition}
\newtheorem{lemma}[theorem]{Lemma}
\newtheorem{corollary}[theorem]{Corollary}

\theoremstyle{definition}
\newtheorem{definition}[theorem]{Definition}

\theoremstyle{remark}

\DeclareMathOperator{\diam}{diam}
\DeclareMathOperator{\tw}{tw}
\DeclareMathOperator{\degen}{degen}
\DeclareMathOperator{\scol}{scol}
\DeclareMathOperator{\SReach}{SReach}

\begin{document}

\maketitle
\vspace*{-1.3em}
{\small\noindent{\bfseries Abstract}\ For positive integers $k$ and $r$, a $(k,r)$-coloring of a finite graph $G$ is a proper $k$-coloring in which the neighborhood of each vertex $v$ receives at least $\min\{d_G(v),r\}$ distinct colors. The reconfiguration graph $R_k^r(G)$ has all $(k,r)$-colorings of $G$ as vertices, with two colorings adjacent if and only if they differ at exactly one vertex. Let $m_r(G)$ be the least positive integer $K$ such that $R_k^r(G)$ is nonempty and connected for all $k\ge K$, and for a nonempty graph class $\mathcal{F}$, set $m_r(\mathcal{F})=\sup_{G\in\mathcal{F}}m_r(G)$.  Using neighborhood witness auxiliary graphs, we determine the exact connectivity and linear-diameter thresholds for trees and forests when $r\ge1$, and for cycles and unicyclic graphs when $r\ge2$. Moreover, $\diam(R_4^2(P_n))=\Theta(n^2)$ for paths $P_n$. For every graph $G$, we prove $m_r(G)\le(\scol_2(G)-1)r+2$ with corresponding diameter bounds, where $\scol_2(G)$ is the strong $2$-coloring number; in particular, $m_r(G)\le tr+2$ when $G$ has treewidth at most $t$. For the class $\mathcal{K}$ of $K_4$-minor-free graphs, we establish $m_2(\mathcal{K})=6$, $m_3(\mathcal{K})=7$, and $\lfloor3r/2\rfloor+2\le m_r(\mathcal{K})\le\lceil3r/2\rceil+2$ for $r\ge4$. We also obtain bounds for graphs of bounded Euler genus and for $K_h$-minor-free graphs.\par}

{\small\noindent{\bfseries Keywords:} $r$-hued coloring, reconfiguration graph, treewidth, minor-free graph, strong $2$-coloring number, Euler genus\par}

{\small\noindent{\bfseries Mathematics Subject Classification:} 05C15, 05C05, 05C10\par}

\emergencystretch=3em

\section{Introduction}
Unless stated otherwise, all graphs considered in this paper are finite and simple, with nonempty vertex sets. For terminology and notation not defined here, we follow Bondy and Murty~\cite{BondyMurty2008}. For a graph $G=(V(G),E(G))$, we let $n(G)=|V(G)|$ and $e(G)=|E(G)|$ denote its order and size, respectively. For $v\in V(G)$, let $N_G(v)=\{u\in V(G):uv\in E(G)\}$, $N_G[v]=N_G(v)\cup\{v\}$, and $d_G(v)=|N_G(v)|$ denote its neighborhood, closed neighborhood, and degree, respectively. We denote the minimum and maximum degrees of $G$ by $\delta(G)$ and $\Delta(G)$, respectively. For $S\subseteq V(G)$, we use $G[S]$ to denote the subgraph induced by $S$. The union of two graphs $G_1$ and $G_2$ is $G_1\cup G_2=(V(G_1)\cup V(G_2),E(G_1)\cup E(G_2))$. For $u,v\in V(G)$, let $d_G(u,v)$ denote the distance between $u$ and $v$ in $G$. We use $\diam(G)$, $\tw(G)$, and $\degen(G)$ to denote the diameter, treewidth, and degeneracy of $G$, respectively.

The \emph{square} $G^2$ of $G$ is the simple graph on $V(G)$ in which two distinct vertices are adjacent if and only if their distance in $G$ is at most $2$. For a positive integer $k$, write $\bar{k} = \{1, 2, \ldots, k\}$.

Dynamic coloring was introduced by Montgomery~\cite{Montgomery2001} and studied by Lai, Montgomery, and Poon~\cite{LaiMontgomeryPoon2003}. Lai et al.~\cite{LaiEtAl2006} generalized dynamic coloring to $r$-hued coloring. Let $k$ and $r$ be positive integers. A $(k,r)$-coloring of a graph $G$ is a mapping $c:V(G)\to\bar{k}$ satisfying the following conditions:
\begin{itemize}
\item[(C1)] $c(u) \neq c(v)$ for every edge $uv \in E(G)$.
\item[(C2)] $|c(N_G(v))| \ge \min\{d_G(v), r\}$ for every vertex $v \in V(G)$, where $c(S) = \{c(u) : u \in S\}$.
\end{itemize}
The $r$-hued chromatic number $\chi_r(G)$ of $G$ is the smallest integer $k$ such that $G$ has a $(k,r)$-coloring. The $(k,r)$-colorings are precisely the $k$-colorings when $r=1$, the dynamic $k$-colorings when $r=2$, and the $2$-distance $k$-colorings when $r \ge \Delta(G)$. See the survey~\cite{ChenFanLaiXu2022}. Song, Fan, Chen, Sun, and Lai~\cite{SongFanChenSunLai2014} established the sharp bounds $\chi_r(G) \le r+3$ for $r \in \{2,3\}$ and $\chi_r(G) \le \lfloor 3r/2 \rfloor + 1$ for $r \ge 4$ on $K_4$-minor-free graphs.

The strong $2$-coloring number was introduced by Kierstead and Yang~\cite{KiersteadYang2003}.
Let $G$ be a graph and $L$ be a linear ordering of $V(G)$, written $<$ in place of $<_L$. For $x \in V(G)$, a vertex $y \in V(G)$ is \emph{strongly $2$-reachable} from $x$ in $(G, L)$ if $y \le x$ and there is a path in $G$ of length at most $2$ between $x$ and $y$ whose internal vertex, if any, is greater than $x$ in $L$. Let $\SReach_2[G, L, x]$ denote the set of all vertices strongly $2$-reachable from $x$ in $(G, L)$. The \emph{strong $2$-coloring number} of $G$ is
\[
\scol_2(G) = \min_L \max_{x \in V(G)} \bigl|\SReach_2[G, L, x]\bigr|,
\]
where the minimum is taken over all linear orderings $L$ of $V(G)$.

A \emph{tree decomposition} of a graph $G$ is a pair $(T, (X_u)_{u \in V(T)})$, where $T$ is a tree and each \emph{bag} $X_u$ is a subset of $V(G)$, such that $\bigcup_{u \in V(T)} X_u = V(G)$, for every edge $xy \in E(G)$ some bag $X_u$ contains both $x$ and $y$, and for every $v \in V(G)$ the subgraph $T[\{u \in V(T) : v \in X_u\}]$ is connected. The \emph{width} of $(T, (X_u)_{u \in V(T)})$ is $\max_{u \in V(T)} |X_u| - 1$, and the \emph{treewidth} $\tw(G)$ of $G$ is the minimum width over all tree decompositions of $G$.

Recently, Goetze and Ueckerdt~\cite{GoetzeUeckerdt2026} proved the general upper bound $\chi_r(G) \le (\scol_2(G)-1)r + 1$ for every graph $G$. Since $\scol_2(G) \le \tw(G) + 1$~\cite{GroheEtAl2018,GoetzeUeckerdt2026}, their bound implies $\chi_r(G) \le \tw(G)r + 1$.

The $k$-coloring reconfiguration graph $R_k(G)$ has all $k$-colorings of $G$ as its vertices, with two colorings adjacent if and only if they differ on exactly one vertex of $G$. Single-vertex recoloring originated in the Markov chain mixing framework of Jerrum~\cite{Jerrum1995} and has been studied extensively~\cite{Cereceda2007,CerecedaVanDenHeuvelJohnson2008,VanDenHeuvel2013,Nishimura2018}. Recall that a graph $H$ is \emph{$d$-degenerate} if its vertices admit a deletion ordering in which each vertex has at most $d$ neighbors occurring after it in the ordering. The \emph{degeneracy} $\degen(H)$ of $H$ is the smallest nonnegative integer $d$ such that $H$ is $d$-degenerate. It satisfies $\chi(H) \le \degen(H) + 1 \le \tw(H) + 1$. Cereceda's conjecture~\cite{Cereceda2007} asserts that $\diam(R_k(G)) = O_d(n^2)$ for every $d$-degenerate graph $G$ of order $n$ and every $k \ge d+2$, while Bartier et al.~\cite{BartierEtAl2023} conjectured that $\diam(R_k(G)) = O_d(n)$ already holds for $k \ge d+3$. Linear diameter bounds are known for graphs of treewidth at most $t \ge 2$ whenever $k \ge 2t+1$~\cite{BartierBousquetHeinrich2021,WangLu2026}. We will use the following established results on $R_k(H)$, where a reconfiguration graph is called nonempty if it has at least one vertex.

\begin{theorem}\label{thm:ordinary}
There exist absolute constants $C', C'' \ge 1$ such that for every integer $d \ge 0$ and every $d$-degenerate graph $H$ of order $n$, the following hold:
\begin{enumerate}
\item[(1)] $R_k(H)$ is nonempty and connected for every integer $k \ge d+2$~\cite{DyerFlaxmanFriezeVigoda2006}.
\item[(2)] $\diam(R_k(H)) \le (C' n)^{d+1}$ for every integer $k \ge d+2$~\cite{BousquetHeinrich2022}.
\item[(3)] $\diam(R_k(H)) \le C'' n^2$ for every integer $k \ge \frac{3}{2}(d+1)$~\cite{BousquetHeinrich2022}.
\item[(4)] $\diam(R_k(H)) \le (d+1)n$ for every integer $k \ge 2d+2$~\cite{BousquetPerarnau2016}.
\end{enumerate}
Moreover, $\diam(R_k(H)) \le 2(n^2+n)$ for every graph $H$ of order $n$ and every integer $k \ge \tw(H)+2$~\cite{BonamyBousquet2018}.
\end{theorem}

For two positive integers $k$ and $r$, and a graph $G$, the $(k,r)$-coloring reconfiguration graph $R_k^r(G)$ is the graph whose vertices are the $(k,r)$-colorings of $G$, with two colorings adjacent if and only if they differ on exactly one vertex of $G$. For a graph $G$, define
\[
m_r(G) = \min\bigl\{K \in \mathbb{Z}^+ : R_k^r(G) \text{ is nonempty and connected for all } k \ge K\bigr\}.
\]
Clearly $R_k^1(G) = R_k(G)$, so $m_1(G)$ is the \emph{mixing number} of $G$, denoted $m(G)$ in~\cite{BonamyBousquet2018} and $m_0(G)$ in~\cite{MynhardtNasserasr2020}. We have $R_k^r(G) = R_k(G^2)$ for $r \ge \Delta(G)$, corresponding to the $2$-distance coloring reconfiguration problem studied by Banerjee, Engels, and Hoang~\cite{BanerjeeEngelsHoang2026}. Note that $\chi_r(G) \le m_r(G) \le n(G) + 1$. Indeed, for every $k\ge n(G)+1$, any $(k,r)$-coloring in which two vertices have the same color uses at most $n(G)-1$ colors. By repeatedly recoloring a vertex whose color occurs at least twice with an unused color, we obtain a coloring in which all vertices have distinct colors. Thus any non-injective $(k,r)$-coloring can be transformed into an injective $(k,r)$-coloring by a sequence of single-vertex recolorings. Each such step preserves~(C1) and never decreases $|c(N_G(u))|$ for any $u \in V(G)$, so~(C2) is also preserved. Moreover, the injective colorings of $G$ induce a subgraph of $R_k^r(G)$ isomorphic to $R_k(K_{n(G)})$, which is nonempty and connected by Theorem~\ref{thm:ordinary}(1). For a nonempty graph class $\mathcal{F}$, set $m_r(\mathcal{F}) = \sup\{m_r(G) : G \in \mathcal{F}\}$ and $\chi_r(\mathcal{F}) = \sup\{\chi_r(G) : G \in \mathcal{F}\}$; clearly $\chi_r(\mathcal{F}) \le m_r(\mathcal{F})$.

Although Goetze and Ueckerdt~\cite{GoetzeUeckerdt2026} recently bounded $\chi_r(G)$ in terms of $\scol_2(G)$ via greedy coloring, reconfiguration presents a different obstacle: distinct $(k,r)$-colorings may rely on incompatible subsets of neighbors to satisfy condition~(C2), so neither connectivity nor diameter bounds follow from a single fixed auxiliary graph. To overcome this, we introduce neighborhood witness auxiliary graphs and combine witness overlap and batch-swapping with degeneracy, treewidth, and probabilistic arguments.

Let $\mathcal{T}$, $\mathcal{C}$, and $\mathcal{U}$ be the classes of trees, cycles, and unicyclic graphs, respectively. A unicyclic graph is a connected graph containing exactly one cycle. Let $\mathcal{T}_t$ be the class of graphs of treewidth at most $t$. In particular, $\mathcal{T}_1$ is the class of forests and $\mathcal{K}=\mathcal{T}_2$ is the class of $K_4$-minor-free graphs. Recall from~\cite{LaiMontgomeryPoon2003,ChenFanLaiXu2022,SongFanChenSunLai2014} that $\chi_r(\mathcal{T}) = \chi_r(\mathcal{T}_1) = r+1$ for $r \ge 1$, $\chi_r(\mathcal{C}) = 5$ and $\chi_r(\mathcal{U}) = \max\{5, r+1\}$ for $r \ge 2$, $\chi_r(\mathcal{K}) = r+3$ for $r \in \{2,3\}$, and $\chi_r(\mathcal{K}) = \lfloor 3r/2 \rfloor + 1$ for $r \ge 4$. Our main results are as follows.

\begin{theorem}\label{thm:trees-forests}
Let $r \ge 1$ be an integer. Then $m_r(\mathcal{T}) = m_r(\mathcal{T}_1) = r+2$. Moreover, for every forest $F \in \mathcal{T}_1$ of order $n$ and every integer $k \ge r+2$,
\[
n\le \diam\bigl(R_k^r(F)\bigr) \le
\begin{cases}
2n^2, & (r,k)\in\{(1,3),(2,4)\},\\
2n, & r=1,\ k\ge4,\\
24n, & r=2,\ k=5,\\
3n, & r=2,\ k\ge6,\\
48n, & r=3,\ k=5,\\
24n, & r\ge3,\ k\ge6.
\end{cases}
\]
Furthermore, $\diam(R_4^2(P_n)) = \Theta(n^2)$ for paths $P_n$ of order $n \ge 4$.
\end{theorem}
For $(r,k)=(1,3)$, the quadratic bound in Theorem~\ref{thm:trees-forests} also matches the lower bound $\diam(R_3(P_n))=\Omega(n^2)$ of Bonamy et al.~\cite{BonamyJohnsonLignosPatelPaulusma2014}.

\begin{theorem}\label{thm:unicyclic}
Let $r \ge 2$ be an integer. Then $m_r(\mathcal{C}) = 6$ and $m_r(\mathcal{U}) = \max\{6, r+2\}$. Moreover, the following hold:
\begin{enumerate}
\item[(1)] $n \le \diam(R_k^r(C_n)) \le 2n+1$ for every cycle $C_n$ of order $n \ge 3$ and every integer $k \ge 6$.
\item[(2)] For every unicyclic graph $G \in \mathcal{U}$ of order $n$ and every integer $k \ge \max\{6, r+2\}$, we have $n \le \diam(R_k^r(G)) \le 4n-5$ if $r = 2$, and $n \le \diam(R_k^r(G)) \le 24n$ if $r \ge 3$.
\end{enumerate}
\end{theorem}

\begin{theorem}\label{thm:scol2}
There exist absolute constants $C', C'' \ge 1$ with the following property. Let $r \ge 1$ and $s \ge 1$ be integers and let $G$ be a graph of order $n$ with $\scol_2(G) \le s$. Set $d = (s-1)r$ and $\Lambda=2(s-1)(r-1)+1$. For each integer $k$, put $b(k)=2$ if $k\ge\Lambda$ and $b(k)=\Lambda+1$ otherwise. Then:
\begin{enumerate}
\item[(1)] $m_r(G) \le d+2$. Moreover, we have
\[
\diam\bigl(R_k^r(G)\bigr) \le
\begin{cases}
(C' n)^{d+1}, & \text{if } r \in \{1,2\},\\
b(k)(C' n)^{d+1}, & \text{if } r \ge 3
\end{cases}
\]
for every integer $k \ge d+2$.
\item[(2)] We have
\[
\diam\bigl(R_k^r(G)\bigr) \le
\begin{cases}
C'' n^2, & \text{if } r \in \{1,2\},\\
b(k)C'' n^2, & \text{if } r \ge 3
\end{cases}
\]
for every integer $k \ge \frac{3}{2}(d+1)$.
\item[(3)] We have
\[
\diam\bigl(R_k^r(G)\bigr) \le
\begin{cases}
(d+1)n, & \text{if } r \in \{1,2\},\\
2(d+1)n, & \text{if } r \ge 3
\end{cases}
\]
for every integer $k \ge 2d+2$.
\end{enumerate}
\end{theorem}

For fixed $s$ and $r$, the bound in Theorem~\ref{thm:scol2}(1) is $O_{s,r}(n^{d+1})$. The upper bound on $m_r(G)$ is one greater than the upper bound on $\chi_r(G)$ due to Goetze and Ueckerdt~\cite{GoetzeUeckerdt2026}. For fixed $s$ and $r$, if Cereceda's conjecture holds, the same argument via Lemmas~\ref{lem:overlap} and~\ref{lem:batches} yields a quadratic diameter bound $O_{s,r}(n^2)$ for every $k\ge d+2$. Similarly, the conjecture of Bartier et al.~\cite{BartierEtAl2023} would yield a linear diameter bound $O_{s,r}(n)$ for every $k\ge d+3$.

\begin{theorem}\label{thm:treewidth-k4}
Let $t \ge 2$ and $r \ge 1$ be integers. Then $m_r(\mathcal{T}_t) \le tr+2$, with equality for $r = 1$. Moreover, for the class $\mathcal{K} = \mathcal{T}_2$ of $K_4$-minor-free graphs, we have $m_r(\mathcal{K}) = \chi_r(\mathcal{K}) + 1$ when $r \in \{2, 3\}$ or $r \ge 4$ is even, namely,
\[
m_r(\mathcal{K}) =
\begin{cases}
6, & \text{if } r = 2,\\
7, & \text{if } r = 3,\\
\frac{3r}{2} + 2, & \text{if } r \ge 4 \text{ is even},
\end{cases}
\]
whereas for every odd $r \ge 5$,
\[
\chi_r(\mathcal{K}) + 1 = \left\lfloor \frac{3r}{2} \right\rfloor + 2 \le m_r(\mathcal{K}) \le \left\lfloor \frac{3r}{2} \right\rfloor + 3 = \chi_r(\mathcal{K}) + 2.
\]
\end{theorem}

In Section~\ref{sec:general}, we also derive sharpened diameter bounds for $K_4$-minor-free graphs (Corollary~\ref{cor:k4-diam}), and use a treewidth bound for witness auxiliary graphs to show that $\diam(R_k^2(G)) \le 2(n^2 + n)$ whenever $k \ge 2t + 3$ for every graph $G$ of order $n$ and treewidth at most $t \ge 0$ (Corollary~\ref{cor:dynamic-tw}; in particular, $\diam(R_k^2(G)) = O(n^2)$ for $G \in \mathcal{K}$ and $k \ge 7$). In addition, a minor-density bound for witness auxiliary graphs yields $m_r(G) \le 6r + \max\{0, \gamma - 3\} + 2$ for every graph $G$ of Euler genus at most $\gamma$ and an $O(hr\sqrt{\log h})$ upper bound on $m_r(G)$ for $K_h$-minor-free graphs, together with corresponding diameter bounds (Corollary~\ref{cor:extensions} and the remarks following it).

The rest of the paper is organized as follows. Section~\ref{sec:witness} introduces witness auxiliary graphs and proves a general connectivity criterion (Proposition~\ref{prop:conn}) as well as lemmas on the overlap of witness sets (Lemma~\ref{lem:overlap}) and on batch-swapping between witness systems (Lemma~\ref{lem:batches}). Section~\ref{sec:sparse} proves Theorems~\ref{thm:trees-forests} and~\ref{thm:unicyclic}. Section~\ref{sec:general} establishes Theorems~\ref{thm:scol2} and~\ref{thm:treewidth-k4}, together with sharpened diameter bounds for $K_4$-minor-free graphs and graphs of bounded treewidth, as well as bounds for graphs of bounded genus and graphs excluding a complete minor. Section~\ref{sec:open} concludes with remarks and open problems.

\section{Neighborhood Witness Auxiliary Graphs}\label{sec:witness}

In $(k,r)$-coloring reconfiguration, a recoloring may still violate condition~(C2) at a neighbor of the recolored vertex. To reduce $(k,r)$-coloring reconfiguration to $k$-coloring reconfiguration, we enforce condition~(C2) by turning a chosen subset of each neighborhood into a clique.

\begin{definition}\label{def:witness}
Let $G$ be a graph and $r \ge 1$ an integer. For each $v \in V(G)$, set $q(v) = \min\{d_G(v), r\}$. A subset $W_v \subseteq N_G(v)$ with $|W_v| = q(v)$ is a \emph{neighborhood witness set} of $v$ (centered at $v$), and $\mathcal{W} = (W_v)_{v \in V(G)}$ is a \emph{witness system} of $G$ (with parameter $r$). The \emph{witness auxiliary graph} associated with $\mathcal{W}$ is the simple graph
\[
Q_{\mathcal{W}} = \left(V(G),\, E(G) \cup \bigcup_{v \in V(G)} \binom{W_v}{2}\right),
\]
where $\binom{W_v}{2}$ denotes the set of all $2$-element subsets of $W_v$.
\end{definition}

\begin{proposition}\label{prop:witness}
Let $G$ be a graph and let $k, r \ge 1$ be integers.
\begin{enumerate}
\item[(1)] Every $k$-coloring of $Q_{\mathcal{W}}$ is a $(k,r)$-coloring of $G$ for every witness system $\mathcal{W}$ of $G$.
\item[(2)] For every $(k,r)$-coloring $c$ of $G$, there exists a witness system $\mathcal{W}$ of $G$ such that $c$ is a $k$-coloring of $Q_{\mathcal{W}}$.
\item[(3)] $R_k(Q_{\mathcal{W}})$ is an induced subgraph of $R_k^r(G)$ for every witness system $\mathcal{W}$ of $G$. In particular, $d_{R_k^r(G)}(\alpha, \beta) \le d_{R_k(Q_{\mathcal{W}})}(\alpha, \beta)$ for all $\alpha, \beta \in V(R_k(Q_{\mathcal{W}}))$.
\end{enumerate}
\end{proposition}

\begin{proof}
Since $E(G) \subseteq E(Q_{\mathcal{W}})$ and each $W_v \subseteq N_G(v)$ induces a complete subgraph of $Q_{\mathcal{W}}$, every $k$-coloring $c$ of $Q_{\mathcal{W}}$ satisfies~(C1) on $G$ and $|c(N_G(v))| \ge |c(W_v)| = q(v)$ for every $v \in V(G)$, proving~(1). Conversely, given a $(k,r)$-coloring $c$ of $G$, condition~(C2) allows us to pick a $q(v)$-element subset $W_v \subseteq N_G(v)$ on which $c$ is injective for each $v \in V(G)$. Then $c$ is a $k$-coloring of $Q_{\mathcal{W}}$, proving~(2). Finally, adjacency in both $R_k(Q_{\mathcal{W}})$ and $R_k^r(G)$ is defined by differing on exactly one vertex of $G$, so~(1) implies that $R_k(Q_{\mathcal{W}})$ is an induced subgraph of $R_k^r(G)$, yielding~(3).
\end{proof}

Throughout the paper, a recoloring sequence is regarded as a walk in the corresponding reconfiguration graph. Deleting closed subwalks if necessary converts it into a path without increasing its length or the number of recolorings of any vertex.

We also obtain the lower bound $\diam(R_k^r(G)) \ge n(G)$ whenever $R_k^r(G)$ is nonempty and connected and $k \ge 2$. Indeed, given any $\alpha \in V(R_k^r(G))$, we obtain another $(k,r)$-coloring $\beta$ by replacing color $i$ with color $i+1$ for $1\le i<k$ and color $k$ with color $1$. Since $k\ge 2$, we have $\beta(v)\neq\alpha(v)$ for every $v\in V(G)$, so any path from $\alpha$ to $\beta$ in $R_k^r(G)$ has length at least $n(G)$.

Since different $(k,r)$-colorings may require different witness systems, the connectivity of each $R_k(Q_{\mathcal{W}})$ alone does not imply that $R_k^r(G)$ is connected. Nevertheless, a uniform degeneracy bound on all witness auxiliary graphs with parameter $r$ already suffices for connectivity.

\begin{proposition}\label{prop:conn}
Let $r \ge 1$ and $d \ge 0$ be integers, and let $G$ be a graph. If every witness auxiliary graph of $G$ with parameter $r$ is $d$-degenerate, then $m_r(G) \le d + 2$.
\end{proposition}

\begin{proof}
Let $k \ge d + 2$ be an integer. An arbitrary witness auxiliary graph of $G$ with parameter $r$ is $(d+1)$-colorable, so $R_k^r(G)$ is nonempty by Proposition~\ref{prop:witness}(1). Fix $\alpha, \beta \in V(R_k^r(G))$, and choose witness systems $\mathcal{A}, \mathcal{B}$ of $G$ with $\alpha \in V(R_k(Q_{\mathcal{A}}))$ and $\beta \in V(R_k(Q_{\mathcal{B}}))$ by Proposition~\ref{prop:witness}(2). Transforming $\mathcal{A}$ into $\mathcal{B}$ by replacing one element of $A_v \setminus B_v$ with an element of $B_v \setminus A_v$ at a time yields a sequence of witness systems $\mathcal{W}^0 = \mathcal{A}, \mathcal{W}^1, \ldots, \mathcal{W}^{m^*} = \mathcal{B}$ with parameter $r$. Put $Q_i = Q_{\mathcal{W}^i}$. For each $1 \le i \le m^*$, if $y$ is the incoming vertex in step $i$, then every edge of $Q_i$ absent from $Q_{i-1}$ is incident with $y$. Properly coloring $Q_{i-1} - y$ with $d+1$ colors and assigning $y$ a spare color yields a common $k$-coloring of $Q_{i-1}$ and $Q_i$. Each $R_k(Q_i)$ is connected by Theorem~\ref{thm:ordinary}(1), and consecutive graphs $R_k(Q_{i-1})$ and $R_k(Q_i)$ share the common $k$-coloring of $Q_{i-1}\cup Q_i$ constructed above, so paths in $R_k(Q_0),\ldots,R_k(Q_{m^*})$ concatenate into a walk from $\alpha$ to $\beta$ in $R_k^r(G)$ by Proposition~\ref{prop:witness}(3).
\end{proof}

To obtain diameter bounds, we consider the relationship between witness systems associated with different colorings. A witness system $\mathcal{W}$ of $G$ is a \emph{common witness system} for two $(k,r)$-colorings $\alpha$ and $\beta$ of $G$ if both $\alpha$ and $\beta$ are $k$-colorings of $Q_{\mathcal{W}}$.

\begin{lemma}\label{lem:overlap}
Let $G$ be a graph, let $r \ge 2$ and $k \ge 1$ be integers, and let $\alpha, \beta \in V(R_k^r(G))$. There exist witness systems $\mathcal{A} = (A_v)_{v \in V(G)}$ and $\mathcal{B} = (B_v)_{v \in V(G)}$ of $G$ with $\alpha \in V(R_k(Q_{\mathcal{A}}))$ and $\beta \in V(R_k(Q_{\mathcal{B}}))$ such that $|A_v \cup B_v| \le 2r - 2$ for every $v \in V(G)$. Furthermore, $\mathcal{A} = \mathcal{B}$ if $r = 2$.
\end{lemma}

\begin{proof}
We choose $A_v$ and $B_v$ independently at each $v \in V(G)$. If $d_G(v) \le r$, then we set $A_v = B_v = N_G(v)$, so $|A_v \setminus B_v| = 0$ and $|A_v \cup B_v| = d_G(v) \le r \le 2r-2$.

Assume now that $d_G(v) > r$, so $q(v) = r \ge 2$, $|\alpha(N_G(v))| \ge r$, and $|\beta(N_G(v))| \ge r$. Choose $x,y \in N_G(v)$ with $\alpha(x) \neq \alpha(y)$. If $\beta(x) = \beta(y)$, choose $z \in N_G(v)$ with $\beta(z) \neq \beta(x)$. Since $\alpha(x) \neq \alpha(y)$, we may assume by symmetry that $\alpha(x) \neq \alpha(z)$. In this case, replace $y$ by $z$. Thus, both $\alpha$ and $\beta$ are injective on $\{x,y\}$. Extend $\{x,y\}$ to $r$-element subsets $A_v, B_v \subseteq N_G(v)$ on which $\alpha$ and $\beta$ are injective, respectively. Then $|A_v \cap B_v| \ge 2$, which implies $|A_v \cup B_v| \le 2r - 2$ and $|A_v \setminus B_v| \le r - 2$. When $r = 2$, this forces $|A_v \setminus B_v| = 0$ for all $v \in V(G)$, so $\mathcal{A} = \mathcal{B}$.
\end{proof}

\begin{lemma}\label{lem:batches}
Let $r\ge3$, $d\ge0$, $\Lambda\ge1$, and $k\ge d+2$ be integers, let $L^*\ge0$ be a real number, and let $G$ be a graph. Suppose that for every witness system $\mathcal W$ of $G$ with parameter $r$, the graph $Q_{\mathcal W}$ is $d$-degenerate and $\diam(R_k(Q_{\mathcal W}))\le L^*$, and that every witness auxiliary graph of $G$ with parameter $2r-2$ is $\Lambda$-colorable. Then $R_k^r(G)$ is nonempty and connected and
\[
 \diam(R_k^r(G))\le (\Lambda+1)L^* .
\]
If $k\ge\Lambda$, this improves to $2L^*$.
\end{lemma}
\begin{proof}
An arbitrary witness auxiliary graph of $G$ with parameter $r$ is $(d+1)$-colorable, giving nonemptiness by Proposition~\ref{prop:witness}(1). Fix endpoint colorings $\alpha,\beta\in V(R_k^r(G))$ and choose witness systems $\mathcal A,\mathcal B$ as in Lemma~\ref{lem:overlap}. Extend each $A_v\cup B_v$ to a set of size $\min\{d_G(v),2r-2\}$ in $N_G(v)$, and denote the resulting witness auxiliary graph by $Q^*$. Then $Q^*$ contains every witness auxiliary graph obtained by choosing each witness set inside $A_v\cup B_v$. If $k\ge\Lambda$, any $\Lambda$-coloring of $Q^*$ gives a common $k$-coloring of $Q_{\mathcal A}$ and $Q_{\mathcal B}$, so two walks of length at most $L^*$ suffice by Proposition~\ref{prop:witness}(3).

For the general bound, fix a proper $\Lambda$-coloring of $Q^*$ and write its color classes as $S_1,\ldots,S_\Lambda$. At each $v\in V(G)$, pair the elements of $A_v\setminus B_v$ bijectively with those of $B_v\setminus A_v$. In round $i$, perform all replacements whose incoming element lies in $S_i$. At most one such element occurs at any one center, since $B_v$ is contained in the witness set of $v$ in $Q^*$ and hence forms a clique in $Q^*$. This defines witness systems $\mathcal W^0=\mathcal A,\ldots,\mathcal W^\Lambda=\mathcal B$ with parameter $r$. Put $Q_i=Q_{\mathcal W^i}$.

For each $1\le i\le\Lambda$, every edge of $Q_i$ absent from $Q_{i-1}$ has an endpoint in $S_i$, and $S_i$ is independent in both graphs. Properly color the vertices of $V(G)\setminus S_i$ in $Q_{i-1}$ with $d+1$ colors and give all vertices of $S_i$ the same spare color. This yields a common $k$-coloring of $Q_{i-1}$ and $Q_i$. Joining consecutive common colorings, including the original endpoints, by at most $\Lambda+1$ walks of length at most $L^*$ and applying Proposition~\ref{prop:witness}(3) gives a walk from $\alpha$ to $\beta$ in $R_k^r(G)$ of length at most $(\Lambda+1)L^*$.
\end{proof}

\section{Forests, Cycles, and Unicyclic Graphs}\label{sec:sparse}

\begin{lemma}\label{lem:sparse}
Let $r \ge 2$ be an integer.
\begin{enumerate}
\item[(1)] The graph $Q_{\mathcal{W}}$ is chordal with clique number at most $r+1$ and hence $\tw(Q_{\mathcal{W}})\le r$ for every witness system $\mathcal{W}$ of a graph $G\in\mathcal{T}_1$. Moreover, $\degen(Q_{\mathcal{A}}\cup Q_{\mathcal{B}})\le r$ for any two witness systems $\mathcal{A}$ and $\mathcal{B}$ of $G$.
\item[(2)] If $G \in \mathcal{U}$, then $\degen(Q_{\mathcal{W}}) \le \max\{r, 4\}$ for every witness system $\mathcal{W}$ of $G$, and $\degen(Q_{\mathcal{A}} \cup Q_{\mathcal{B}}) \le \max\{r+1, 4\}$ for any two witness systems $\mathcal{A}, \mathcal{B}$ of $G$.
\end{enumerate}
\end{lemma}

\begin{proof}
If $G \in \mathcal{T}_1$, choose a root in each component of $G$ and let $D$ be the set of roots. If $G \in \mathcal{U}$, let $C_\ell$ be the unique cycle of $G$ ($\ell \ge 3$) and set $D = V(C_\ell)$. Every vertex $v \in V(G) \setminus D$ has a unique neighbor closer to $D$ than $v$, called its \emph{parent}, and its remaining neighbors are its \emph{children}. For each vertex $v \in D$, every neighbor of $v$ outside $D$ is a child of $v$.

Let $\mathcal{W}, \mathcal{A}, \mathcal{B}$ be arbitrary witness systems of $G$ and set $Q^+ = Q_{\mathcal{A}} \cup Q_{\mathcal{B}}$. We use the same elimination ordering of $V(G) \setminus D$ for both $Q_{\mathcal{W}}$ and $Q^+$. Process all vertices $p \in V(G)$ in non-increasing order of their distance from $D$. When $p$ is processed, let $S$ be the set of children of $p$ and put $N_p^- = N_G(p) \setminus S$ and $S' = S \cap A_p \cap B_p$. Delete the vertices of $S \setminus S'$ first and then those of $S'$, in any order within each set. In this way, every vertex outside $D$ is deleted after all of its proper descendants.

Just before a vertex $x \in S$ is deleted, $p$ is its unique remaining neighbor in $G$. Moreover, every remaining neighbor $y$ of $x$ in $Q_{\mathcal{W}}$ distinct from $p$ satisfies $\{x,y\} \subseteq W_p$, since every neighbor in $G$ of a child of $x$ other than $x$ is a proper descendant of $x$ and has already been deleted. Thus, if $H_x$ denotes the remaining induced subgraph of $Q_{\mathcal{W}}$ just before $x$ is deleted, then $N_{H_x}(x) = \{p\}$ if $x \notin W_p$, and $N_{H_x}(x) \subseteq \{p\} \cup (W_p \setminus \{x\})$ if $x \in W_p$. Since $\{p\} \cup W_p$ is a clique in $Q_{\mathcal{W}}$, in either case $N_{H_x}(x)$ is a nonempty clique of size at most $q(p) \le r$.

Similarly, every remaining neighbor $y$ of $x$ in $Q^+$ distinct from $p$ satisfies $\{x,y\} \subseteq A_p$ or $\{x,y\} \subseteq B_p$. If $x \in S \setminus S'$, then $x$ belongs to at most one of $A_p$ and $B_p$, so its remaining degree $d_{\mathrm{rem}}(x)$ in $Q^+$ is at most $r$. If $x \in S'$, then all vertices of $S \setminus S'$ have already been deleted, so every remaining vertex of $A_p \cup B_p$ lies in $S' \cup N_p^-$. When $|S'| = r$, we have $A_p = B_p = S'$, and hence $d_{\mathrm{rem}}(x) \le r$. Otherwise, $|S'| \le r - 1$, and
\[
d_{\mathrm{rem}}(x) \le 1 + (|S'| - 1) + |N_p^-| \le r - 1 + |N_p^-|.
\]

(1) Suppose that $G \in \mathcal{T}_1$. Since the vertices of $D$ lie in distinct components of $G$, both $Q_{\mathcal{W}}[D]$ and $Q^+[D]$ are edgeless. Appending the vertices of $D$ in any order to the above elimination ordering gives a perfect elimination ordering of $Q_{\mathcal{W}}$ in which each vertex has at most $r$ later neighbors. Therefore $Q_{\mathcal{W}}$ is chordal with clique number at most $r+1$, and hence $\tw(Q_{\mathcal{W}}) \le r$. Moreover, since $|N_p^-| \le 1$ for every $p \in V(G)$, each vertex has at most $r$ later neighbors in $Q^+$ under the same ordering. Thus $\degen(Q^+) \le r$.

(2) Suppose that $G \in \mathcal{U}$. Since $C_\ell$ is the unique cycle of $G$, it has no chord and no vertex outside $C_\ell$ has two neighbors on $C_\ell$; hence $C_\ell \subseteq Q_{\mathcal{W}}[D] \subseteq C_\ell^2$ and $C_\ell \subseteq Q^+[D] \subseteq C_\ell^2$. In particular, both $Q_{\mathcal{W}}[D]$ and $Q^+[D]$ have maximum degree at most $4$. Since every vertex outside $D$ has at most $r$ remaining neighbors in $Q_{\mathcal{W}}$ and, as $|N_p^-| \le 2$ for every $p \in V(G)$, at most $r+1$ remaining neighbors in $Q^+$ when it is deleted, appending the vertices of $D$ in any order to the above elimination ordering yields $\degen(Q_{\mathcal{W}}) \le \max\{r, 4\}$ and $\degen(Q^+) \le \max\{r+1, 4\}$.
\end{proof}

\begin{lemma}\label{lem:extension}
Let $k\ge 6$, $\mu\ge 3$, and $L_0\ge 0$ be integers, let $H$ be a graph, and $H_0$ be an induced subgraph of $H$, and let $u_1,\ldots,u_{n_0}$ be an ordering of $V(H)\setminus V(H_0)$, where $n_0=|V(H)\setminus V(H_0)|$. Set $H_j=H[V(H_0)\cup\{u_1,\ldots,u_j\}]$ for $0\le j\le n_0$, and suppose that $|N_{H_j}(u_j)|\le 2$ for every $1\le j\le n_0$. Let $\alpha,\beta\in V(R_k(H))$, and suppose that $R_k(H_0)$ contains a walk of length at most $L_0$ from $\alpha|_{V(H_0)}$ to $\beta|_{V(H_0)}$ in which every vertex of $H_0$ is recolored at most $2\mu-3$ times and at most one vertex of $H_0$ is recolored more than $\mu$ times. Then $d_{R_k(H)}(\alpha,\beta)\le L_0+\mu n_0$.
\end{lemma}

\begin{proof}
Let $\Sigma_0$ be the given walk in $R_k(H_0)$. By induction on $j\in\{0,1,\ldots,n_0\}$, we construct a walk $\Sigma_j$ in $R_k(H_j)$ from $\alpha|_{V(H_j)}$ to $\beta|_{V(H_j)}$ of length at most $L_0+j\mu$ in which every vertex of $H_j$ is recolored at most $2\mu-3$ times and at most one vertex of $H_j$ is recolored more than $\mu$ times. The base case $j=0$ holds by hypothesis.

For $1\le j\le n_0$, we obtain $\Sigma_j$ from $\Sigma_{j-1}$ by inserting recolorings of $u_j$ (keeping $u_j$ fixed during all other steps), leaving the number of recolorings of every vertex of $H_{j-1}$ unchanged. Put $N_j=N_{H_j}(u_j)$, so $|N_j|\le 2$, and let $T^*$ be the total number of recolorings of vertices of $N_j$ in $\Sigma_{j-1}$. By the induction hypothesis, at most one vertex of $N_j$ is recolored more than $\mu$ times (and at most $2\mu-3$ times), while any other vertex of $N_j$ is recolored at most $\mu$ times, so $T^*\le (2\mu-3)+\mu=3\mu-3$. Keep $u_j$ at its current color until some recoloring of a vertex of $N_j$, say the $i$-th one, would assign the current color of $u_j$. Just before that step, at least $k-|N_j|\ge 4$ colors do not appear on $N_j$; forbidding the target colors of the $i$-th recoloring of $N_j$ and up to two subsequent recolorings of $N_j$ excludes at most three colors, one of which is the current color of $u_j$, and leaves at least one color that is absent from $N_j$ and is assigned at none of those (at most three) steps. Recoloring $u_j$ to that color prevents any conflict at $u_j$ during those steps, so consecutive conflicts at $u_j$ are separated by at least three recolorings of vertices of $N_j$. Hence $u_j$ needs at most $\lceil T^*/3\rceil\le \mu-1$ avoidance recolorings, followed by at most one final recoloring to $\beta(u_j)$, if its color is not already $\beta(u_j)$. These recolorings are legal, since $\alpha$ and $\beta$ are proper on $H_j$, every intermediate color of $u_j$ is absent from $N_j$ when it is assigned, and all vertices of $N_j$ already have their $\beta$-colors before the final recoloring. Thus $u_j$ is recolored at most $\mu\le 2\mu-3$ times, preserving the induction invariant and increasing the walk length by at most $\mu$. Setting $j=n_0$ yields $d_{R_k(H)}(\alpha,\beta)\le L_0+\mu n_0$.
\end{proof}

\begin{lemma}\label{lem:cycle-base}
Let $C_\ell=w_1w_2\cdots w_\ell w_1$ be a cycle of length $\ell\ge3$, and let $H_0$ be a spanning subgraph of $C_\ell^2$ containing $C_\ell$. For every integer $k\ge6$ and any two colorings $\alpha_0,\beta_0\in V(R_k(H_0))$, there exists a path from $\alpha_0$ to $\beta_0$ in $R_k(H_0)$ of length at most $2\ell+1$ in which $w_\ell$ is recolored at most $5$ times and every other vertex of $H_0$ is recolored at most $4$ times.
\end{lemma}

\begin{proof}
Since $\Delta(H_0)\le4$ and $k\ge6$, each vertex can be recolored to a color different from its current color and not used by any of its neighbors. Starting from $\alpha_0$, we process $w_1,\ldots,w_\ell$ in order. At step $i$, a neighbor of $w_i$ whose current color is $\beta_0(w_i)$ is called a \emph{blocking neighbor}. We recolor each blocking neighbor to a color different from its current color and not used by any of its neighbors, and recolor $w_i$ to $\beta_0(w_i)$ if necessary. No earlier vertex blocks $w_i$, since every earlier vertex already has its target color and $\beta_0$ is proper. Moreover, two adjacent neighbors cannot both block $w_i$.

Since $w_2w_3\in E(H_0)$ and $w_3w_4\in E(H_0)$ when $\ell\ge4$, the numbers of blocking neighbors at successive steps are at most $1,1,0$ for $\ell=3$ and at most $2,1,1,0$ for $\ell=4$, giving length at most $5$ and $8$, respectively. For $\ell\ge5$, the later neighbors lie in the two adjacent pairs $\{w_2,w_3\}$ and $\{w_{\ell-1},w_\ell\}$ at step $1$. They lie in $\{w_3,w_4,w_\ell\}$ with $w_3w_4\in E(H_0)$ at step $2$. Thus at most two neighbors block at either step. At steps $3\le i\le\ell-2$ the only possible blockers are the adjacent vertices $w_{i+1},w_{i+2}$, and at the final two steps there are at most one and zero blockers. The length is therefore at most $3+3+2(\ell-4)+2+1=2\ell+1$. Each vertex is recolored at most once at its own step and once for each earlier neighbor. For $\ell\ge5$, the numbers of earlier neighbors in $C_\ell^2$ are at most four for $w_\ell$, three for $w_{\ell-1}$, and two otherwise. For $\ell\le4$ they are at most $\ell-1$.
\end{proof}

A quadratic diameter upper bound for $R_k^2(P_n)$ when $k \ge 4$ follows both from the chordal-graph result of Bonamy et al.~\cite{BonamyJohnsonLignosPatelPaulusma2014} and from the $2$-distance coloring reconfiguration result of Banerjee, Engels, and Hoang~\cite{BanerjeeEngelsHoang2026}. We establish a matching lower bound for $k = 4$ by lifting the sequence of colors missing from consecutive triangles to an infinite $3$-regular tree.

\begin{proposition}\label{prop:path-lower}
$\diam(R_4^2(P_n)) \ge \frac{1}{3}\left\lfloor\frac{(n-2)^2}{4}\right\rfloor$
for every integer $n \ge 4$.
\end{proposition}

\begin{proof}
We write $P_n = v_1 v_2 \cdots v_n$ and $N = n - 2 \ge 2$. Since $d_{P_n}(v_i) = 2$ for $2 \le i \le n-1$, we have $R_4^2(P_n) = R_4(P_n^2)$. Since $\degen(P_n^2) \le \tw(P_n^2) \le 2$ by Lemma~\ref{lem:sparse}(1), Theorem~\ref{thm:ordinary}(1) ensures that this reconfiguration graph is connected. For any $c \in V(R_4(P_n^2))$ and $1 \le i \le N$, the triangle $T_i = \{v_i, v_{i+1}, v_{i+2}\}$ in $P_n^2$ uses three distinct colors from $\bar{4}$, leaving a unique missing color $\xi_i(c) \in \bar{4} \setminus c(T_i)$.

Let $\widetilde{K}_4$ be an infinite $3$-regular tree equipped with a labeling $\varphi:V(\widetilde{K}_4)\to\bar{4}$ such that the three neighbors of each
vertex $u$ receive the three distinct labels in $\bar{4}\setminus\{\varphi(u)\}$. A \emph{lift} of $c\in V(R_4(P_n^2))$ is a sequence $(q_1,\ldots,q_N)$ in
$V(\widetilde{K}_4)$ with $\varphi(q_i)=\xi_i(c)$ for all $1\le i\le N$, such that $q_{i+1}=q_i$ if $\xi_{i+1}(c)=\xi_i(c)$ and $q_iq_{i+1}\in E(\widetilde{K}_4)$
otherwise, for each $1\le i\le N-1$. A lift is uniquely determined by its initial vertex $q_1$ with label $\xi_1(c)$.

Suppose $c' \in V(R_4(P_n^2))$ is obtained from $c$ by recoloring a single vertex $v_j$ from $c(v_j)=x $ to $ c'(v_j)=y \neq x$, and let $I_j = \{i\in\bar{N} : v_j \in T_i\} = \{j-2, j-1, j\} \cap \bar{N}$. For each $i \in I_j$, the two unchanged vertices of $T_i \setminus \{v_j\}$ receive two distinct colors avoiding both $x$ and $y$ because $c$ and $c'$ are both $4$-colorings of $P_n^2$. Thus $c(T_i \setminus \{v_j\}) = c'(T_i \setminus \{v_j\}) = \bar{4} \setminus \{x, y\}$, so $\xi_i(c) = y$ and $\xi_i(c') = x$ for every $i \in I_j$. Consequently, in any lift $(q_1,\ldots,q_N)$ of $c$, we have $q_i=u$ for all $i\in I_j$, where $u$ is a vertex of $\widetilde{K}_4$ with label $y$. Let $w$ be the unique neighbor of $u$ in $\widetilde{K}_4$ with label $x$, and set $q'_i=w$ for $i\in I_j$ and $q'_i=q_i$ for $i\notin I_j$. For any index $i \notin I_j$ with $|i-i'|=1$ for some $i'\in I_j$, the triangles $T_i$ and $T_{i'}$ share the two vertices $T_{i'} \setminus \{v_j\}$, whose colors are the two elements of $\bar{4} \setminus \{x, y\}$, so $\xi_i(c') = \xi_i(c) \in \{x, y\}$. If $\xi_i(c) = y$, then $q'_i = q_i = u$ is adjacent to $w = q'_{i'}$. If $\xi_i(c) = x$, then $q_i$ is the unique neighbor of $u$ with label $x$, so $q'_i = q_i = w = q'_{i'}$. Hence $(q'_1, \ldots, q'_N)$ is a lift of $c'$ with $\sum_{i=1}^N d_{\widetilde{K}_4}(q_i, q'_i) = |I_j| \le 3$.

Now define $\alpha, \beta \in V(R_4(P_n^2))$ by $\alpha(v_j) \equiv j \pmod{4}$ and $\beta(v_j) \equiv 5 - j \pmod{4}$ with values in $\bar{4}$. Then $\xi_i(\alpha) \equiv i + 3 \pmod{4}$ and $\xi_i(\beta) \equiv 2 - i \pmod{4}$. Let $c^0,c^1,\ldots,c^\tau$ be any path from $\alpha$ to $\beta$ in $R_4(P_n^2)$. Starting with an initial lift $(q_1,\ldots,q_N)$ of $\alpha$, we successively apply the above construction to obtain a lift $(q^*_1,\ldots,q^*_N)$ of $\beta$. Thus $3\tau \ge \sum_{i=1}^N d_{\widetilde{K}_4}(q_i, q^*_i)$. By the above congruences, the labels along $(q_1,\ldots,q_N)$ increase by $1$ modulo $4$, whereas those along $(q_1^*,\ldots,q_N^*)$ decrease by $1$ modulo $4$. Hence both sequences are walks without backtracking in the tree $\widetilde{K}_4$ and thus form simple paths $\Gamma$ and $\Gamma^*$ of order $N$, respectively. Moreover, they traverse every common edge in opposite directions.
Let $\pi : V(\widetilde{K}_4) \to V(\Gamma)$ be the nearest-vertex projection onto $\Gamma$, and define $f : \bar{N} \to \bar{N}$ by $\pi(q^*_i) = q_{f(i)}$. If $\Gamma \cap \Gamma^*$ has no edges, then all vertices of $\Gamma^*$ project to the same vertex of $\Gamma$, so $f$ is constant. Otherwise, $\Gamma \cap \Gamma^*$ is a subpath traversed in opposite directions by $\Gamma$ and $\Gamma^*$, and the vertices in $V(\Gamma^*)\setminus V(\Gamma)$ project to the endpoints of this subpath. Thus $f(1), \ldots, f(N)$ is non-increasing. Let $g(i) = i - f(i)$. Then $g(N+1-i) - g(i) \ge N + 1 - 2i$ for $1 \le i \le \lfloor N/2 \rfloor$. Since $d_{\widetilde{K}_4}(q_i, q^*_i) \ge d_{\widetilde{K}_4}(q_i, q_{f(i)}) = |g(i)|$, pairing $i$ with $N+1-i$ yields
\[
3\tau \ge \sum_{i=1}^N |g(i)| \ge \sum_{i=1}^{\lfloor N/2 \rfloor} \bigl(|g(i)| + |g(N+1-i)|\bigr) \ge \sum_{i=1}^{\lfloor N/2 \rfloor} (N + 1 - 2i) = \left\lfloor \frac{N^2}{4} \right\rfloor.
\]
Therefore $\diam(R_4^2(P_n)) \ge \frac{1}{3}\lfloor (n-2)^2 / 4 \rfloor$.
\end{proof}

We next construct short recoloring sequences.

\begin{lemma}\label{lem:linear-witness}
Let $r\ge2$ be an integer and let $\mathcal W$ be a witness system of a graph $G$ of order $n$.
\begin{enumerate}
\item[(1)] If $G$ is a forest, then $R_k(Q_{\mathcal W})$ is nonempty and $\diam(R_k(Q_{\mathcal W}))\le24n$ for every integer $k\ge\max\{5,r+2\}$, improving to $12n$ for $k\ge\max\{6,r+2\}$.
\item[(2)] If $G$ is unicyclic, then $R_k(Q_{\mathcal W})$ is nonempty and $\diam(R_k(Q_{\mathcal W}))\le12n$ for every integer $k\ge\max\{6,r+2\}$.
\end{enumerate}
\end{lemma}

\begin{proof}
In both~(1) and~(2), Lemma~\ref{lem:sparse} gives $\chi(Q_{\mathcal W})\le\degen(Q_{\mathcal W})+1<k$, so $R_k(Q_{\mathcal W})$ is nonempty. Fix two $k$-colorings $\alpha,\beta$ of $Q_{\mathcal W}$.

We first describe a general rule for extending a recoloring sequence from an induced subgraph of $Q_{\mathcal W}$ to a larger one. Let $H$ be an induced subgraph of $Q_{\mathcal W}$, and suppose that $H'$ is an induced subgraph of $Q_{\mathcal W}$ obtained from $H$ by adding a nonempty clique $X$ whose vertices have the same neighborhood $S$ in $H$, where $S$ is a clique and $k\ge |S|+|X|+1$.

Given a fixed recoloring sequence $\Sigma$ on $H$ from $\alpha|_{V(H)}$ to $\beta|_{V(H)}$, for each $v\in V(H)$ let $N_v$ be the number of recolorings of $v$ in $\Sigma$. Let $\Psi=\sum_{v\in S}N_v$ be the total number of recolorings of vertices in $S$, and let $\Psi_0$ be the number of times the color released by one such recoloring is used in the next recoloring of a vertex in $S$. We extend $\Sigma$ to a recoloring sequence on $H'$ from $\alpha|_{V(H')}$ to $\beta|_{V(H')}$ by inserting recolorings of vertices in $X$.

With the colors of vertices in $S$ fixed, let $A$ be the set of colors not used on $S$. Since $|A|=k-|S|\ge |X|+1$, any two injective colorings of $X$ using colors in $A$ can be joined by recoloring each vertex at most twice. Indeed, form a digraph on $A$ by drawing an arc from the current color to the target color of each vertex of $X$ whose color must change. Since both colorings are injective, this digraph is a disjoint union of directed paths and directed cycles. The arcs of each directed path are processed in reverse order, starting at its terminal vertex, and each directed cycle is broken using an unused color in $A$.

Initially, let $A=\bar k\setminus\alpha(S)$ and fix a color $a^*\in A$. Choose an injection from $X$ into $A\setminus\{a^*\}$ uniformly at random and recolor $X$ accordingly, leaving $a^*$ as a spare color. By the observation above, the initial recoloring of $X$ and the final adjustment to $\beta|_X$ cost at most four recolorings per vertex in total.

During $\Sigma$, whenever a vertex of $S$ is to be recolored from $a$ to $a'$, we first recolor the unique vertex of $X$ using $a'$, if any, to the current spare color $a^*$. We then recolor the vertex of $S$ from $a$ to $a'$ and take $a$ as the new spare color. These recolorings are legal because $a^*$ is unused on $S\cup X$ before the step and $a'$ is unused on $X$ when the vertex of $S$ is recolored.

If $A$ is the available color set just before the step, then $a\notin A$ and $a'\in A$, so the new available set is $A'=(A\setminus\{a'\})\cup\{a\}$ and $A'\setminus\{a\}=A\setminus\{a'\}$. This rule defines a bijection from $A\setminus\{a^*\}$ to $A\setminus\{a'\}$ that replaces $a'$ by $a^*$ if $a'\ne a^*$ and leaves all other colors unchanged. Hence, conditional on $\Sigma$, the coloring of $X$ is uniformly distributed over all injections from $X$ into $A'\setminus\{a\}$.

In particular, for each $x\in X$, the conditional probability that $x$ is recolored when a vertex of $S$ is recolored from $a$ to $a'$ is $0$ if $a'=a^*$ and $1/(k-|S|-1)$ otherwise. After each recoloring of a vertex in $S$, the released color becomes the spare color, so $a'=a^*$ at each of the $\Psi_0$ steps. Writing $N_x$ for the total number of recolorings of $x$ in the extended sequence, we obtain
\begin{equation}\label{eq:random-extension}
\mathbb E[N_x\mid\Sigma]\le4+\frac{\Psi-\Psi_0}{k-|S|-1}.
\end{equation}

For any $x\in X$ and $v\in S$, if $T_{x,v}$ counts the recolorings of $x$ made in response to recolorings of $v$, then $\mathbb E[T_{x,v}\mid\Sigma]\le N_v/(k-|S|-1)$. The same bounds hold in expectation for a random previously constructed sequence by conditioning on that entire sequence before choosing the new injection. Subsequent extensions preserve the recolorings of previously added vertices and their order.

Let $D$ be as in Lemma~\ref{lem:sparse} (the set of roots if $G$ is a forest, or $V(C_\ell)$ if $G$ is unicyclic with unique cycle $C_\ell$). We first construct a recoloring sequence on $Q_{\mathcal W}[D]$ from $\alpha|_D$ to $\beta|_D$: if $G$ is a forest, each root is recolored at most once; if $G$ is unicyclic, Lemma~\ref{lem:cycle-base} yields a sequence in which each vertex of $D$ is recolored at most five times.

We then process the parents $p$ in non-decreasing order of their distance from $D$. If the set $X$ of children of $p$ belonging to $W_p$ is nonempty, we first add the vertices of $X$ as a clique with common neighborhood $S=\{p\}\cup(W_p\setminus X)$ in the subgraph already constructed. Then we add the remaining children separately, each with $S=\{p\}$. Indeed, every neighbor $y$ of a child $x$ of $p$ in $Q_{\mathcal W}$ distinct from $p$ is either a proper descendant of $x$ or satisfies $\{x,y\}\subseteq W_p$. The proper descendants of $x$ have not yet been added, and no edge joins children of different parents at the same distance from $D$. If $X$ is nonempty, then $S\cup X=\{p\}\cup W_p$ induces a clique in $Q_{\mathcal W}$; for each child $x$ of $p$ not in $W_p$, the set $\{p,x\}$ induces a clique of size two. In both cases, $k\ge|S|+|X|+1$.

\medskip
\noindent(1) Suppose that $G$ is a forest. Here $|S|\le2$ at every step. If $k\ge6$, we maintain $\mathbb E[N_v]\le12$ for every vertex already present: since $|S|\le2$ and $\mathbb E[\Psi]\le24$, inequality~\eqref{eq:random-extension} gives $\mathbb E[N_x]\le4+24/3=12$.

If $k=5$, we maintain $\mathbb E[N_v]\le24$ for every vertex $v$ already added. If $S=\{p\}$, then $\mathbb E[N_x]\le4+24/3\le24$. Otherwise $S=\{p,p'\}$, where $p'$ is the parent of $p$. Let $p''$ be the parent of $p'$ if it exists. When $p$ was added, its neighborhood in the previously constructed subgraph was contained in $\{p',p''\}$. Let $T_{p,v}$ count the recolorings of $p$ made in response to recolorings of $v$, with this count set to zero if $v$ is absent from that neighborhood. We have $N_p\le4+T_{p,p'}+T_{p,p''}$ and $\mathbb E[T_{p,p''}]\le\mathbb E[N_{p''}]/2$, taking $N_{p''}=0$ if $p''$ does not exist.

Each recoloring counted by $T_{p,p'}$ releases a color that is immediately used in the next recoloring of $p'$. If we consider only the recolorings of $p$ and $p'$, these two recolorings remain consecutive under every later extension. Distinct recolorings counted by $T_{p,p'}$ correspond to distinct recolorings of $p'$, so $\Psi_0\ge T_{p,p'}$. Applying~\eqref{eq:random-extension} gives
\[
\begin{aligned}
\mathbb E[N_x]&\le4+\tfrac12\mathbb E[N_p+N_{p'}-T_{p,p'}]\\
&\le6+\tfrac12\mathbb E[N_{p'}]+\tfrac14\mathbb E[N_{p''}]\le24.
\end{aligned}
\]
The invariant follows by induction. Summing $\mathbb E[N_v]$ over all $v\in V(G)$ yields a recoloring sequence of length at most $24n$ for $k=5$ and at most $12n$ for $k\ge6$.

\medskip
\noindent(2) Suppose that $G$ is unicyclic, so $k\ge6$. Here $|S|\le3$ when $p\in D$ (as $S$ is contained in $p$ and its two neighbors on $C_\ell$) and $|S|\le2$ otherwise (as $S$ is contained in $p$ and its parent). We maintain $\mathbb E[N_v]\le12$ for every vertex already present. For $p\in D$, we have $\Psi\le15$ and $|S|\le3$, so~\eqref{eq:random-extension} gives $\mathbb E[N_x]\le4+15/2\le12$. For $p\notin D$, we have $|S|\le2$ and $\mathbb E[\Psi]\le24$, so $\mathbb E[N_x]\le4+24/3=12$. The invariant follows by induction, and summing $\mathbb E[N_v]$ over all $v\in V(G)$ yields a recoloring sequence of length at most $12n$.
\end{proof}

The bounds in~(1) and~(2) sharpen to $3n$ and $4n-5$, respectively, when $r=2$ and $k\ge6$; see Lemma~\ref{lem:extension} and the proofs of Theorems~\ref{thm:trees-forests} and~\ref{thm:unicyclic}.

\begin{proof}[Proof of Theorem~\ref{thm:trees-forests}]
For every $r \ge 1$, the star $K_{1,r} \in \mathcal{T}$ has $n(K_{1,r}) = r+1$, and its $(r+1, r)$-colorings are precisely the $(r+1)! \ge 2$ bijections $V(K_{1,r}) \to \overline{r+1}$, none of which admits a single-vertex recoloring. Thus $m_r(\mathcal{T}_1) \ge m_r(\mathcal{T}) \ge r+2$.

Recall from Bonamy et al.~\cite[Theorems~2 and~6]{BonamyJohnsonLignosPatelPaulusma2014} that for every chordal graph $H$ of order $n$ and every integer $k \ge \chi(H)+1$, the reconfiguration graph $R_k(H)$ is nonempty and connected with $\diam(R_k(H)) \le 2n^2$. Now let $F\in\mathcal{T}_1$ have order $n$ and let $k\ge r+2$. If $r=1$, then $F$ is a $2$-colorable chordal graph and $k\ge3$, so $R_k^1(F)=R_k(F)$ is nonempty and connected with $\diam(R_k^1(F))\le2n^2$. Theorem~\ref{thm:ordinary}(4) gives the bound $2n$ for $k\ge4$.

Assume now that $r\ge2$. By Lemma~\ref{lem:sparse}(1), every witness auxiliary graph $Q_{\mathcal{W}}$ is chordal with clique number at most $r+1$ and hence is $(r+1)$-colorable. Since $k\ge r+2$, Proposition~\ref{prop:witness}(1) implies that $R_k^r(F)$ is nonempty. Let $\alpha, \beta \in V(R_k^r(F))$. If $r = 2$, Lemma~\ref{lem:overlap} provides a single witness system $\mathcal{W}$ with $\alpha, \beta \in V(R_k(Q_{\mathcal{W}}))$, and Proposition~\ref{prop:witness}(3) gives $d_{R_k^2(F)}(\alpha,\beta)\le d_{R_k(Q_{\mathcal W})}(\alpha,\beta)$, which is at most $2n^2$ for $k=4$ by the chordal-graph bound and at most $24n$ for $k=5$ by Lemma~\ref{lem:linear-witness}(1).

For $r=2$ and $k\ge 6$, let $D$ be a set of roots as in Lemma~\ref{lem:sparse}, and write $V(F)\setminus D=\{u_1,\ldots,u_{n-|D|}\}$ in non-decreasing order of distance from $D$. Set $H_j=Q_{\mathcal{W}}[D\cup\{u_1,\ldots,u_j\}]$ for $0\le j\le n-|D|$. As in the proof of Lemma~\ref{lem:sparse}, $N_{H_j}(u_j)=\{p\}$ if $u_j\notin W_p$, and $N_{H_j}(u_j)\subseteq\{p\}\cup(W_p\setminus\{u_j\})$ if $u_j\in W_p$, where $p$ is the parent of $u_j$ and $|W_p|\le 2$; in either case $|N_{H_j}(u_j)|\le 2$. Since $H_0=Q_{\mathcal{W}}[D]$ is edgeless, $R_k(H_0)$ contains a path of length at most $|D|$ from $\alpha|_D$ to $\beta|_D$ in which each root is recolored at most once. Applying Lemma~\ref{lem:extension} to $H=Q_{\mathcal{W}}$ and $H_0$ with $\mu=3$ and $L_0=|D|$ together with Proposition~\ref{prop:witness}(3) yields $d_{R_k^2(F)}(\alpha,\beta)\le d_{R_k(Q_{\mathcal{W}})}(\alpha,\beta)\le |D|+3(n-|D|)\le 3n$.

If $r \ge 3$, choose witness systems $\mathcal{A}, \mathcal{B}$ for $\alpha, \beta$ by Proposition~\ref{prop:witness}(2). By Lemma~\ref{lem:sparse}(1), we have $\chi(Q_{\mathcal{A}} \cup Q_{\mathcal{B}}) \le \degen(Q_{\mathcal{A}} \cup Q_{\mathcal{B}}) + 1 \le r+1 < k$, so there exists $\eta \in V(R_k(Q_{\mathcal{A}})) \cap V(R_k(Q_{\mathcal{B}}))$. Applying Lemma~\ref{lem:linear-witness}(1) to $Q_{\mathcal{A}}$ and $Q_{\mathcal{B}}$ together with Proposition~\ref{prop:witness}(3) gives
\[
d_{R_k^r(F)}(\alpha, \beta) \le d_{R_k(Q_{\mathcal{A}})}(\alpha, \eta) + d_{R_k(Q_{\mathcal{B}})}(\eta, \beta) \le \begin{cases}48n,& k=5,\\24n,& k\ge6.\end{cases}
\]
In particular, $R_k^r(F)$ is connected for every $k\ge r+2$, so $m_r(\mathcal{T}_1)\le r+2$, which together with the lower bound establishes $m_r(\mathcal{T})=m_r(\mathcal{T}_1)=r+2$. By Section~\ref{sec:witness}, $\diam(R_k^r(F))\ge n$. Finally, Proposition~\ref{prop:path-lower} together with the upper bound $2n^2$ yields $\diam(R_4^2(P_n))=\Theta(n^2)$ for $n\ge4$.
\end{proof}

Note that for forests with $r=2$, a linear diameter bound at $k=5$ also follows from Proposition~\ref{prop:witness}(3), Lemmas~\ref{lem:overlap} and~\ref{lem:sparse}(1), and the result of Bartier, Bousquet, and Heinrich~\cite{BartierBousquetHeinrich2021}; Lemma~\ref{lem:linear-witness}(1) additionally yields explicit constants and covers the case $(r,k)=(3,5)$.

\begin{proof}[Proof of Theorem~\ref{thm:unicyclic}]
For any $C_n\in\mathcal{C}$ and $r\ge2$, $\min\{d_{C_n}(v),r\}=2$ for every vertex $v$, so $R_k^r(C_n)=R_k(C_n^2)$ for all $k\ge1$. Since $C_5^2\cong K_5$, the graph $R_5^r(C_5)$ consists of $5!=120$ isolated vertices. Hence $m_r(\mathcal{C})\ge6$. Conversely, $\Delta(C_n^2)\le4$ ensures that $R_k(C_n^2)$ is nonempty for $k\ge6$, and Lemma~\ref{lem:cycle-base} yields connectivity and $\diam(R_k^r(C_n))\le2n+1$. By Section~\ref{sec:witness}, $\diam(R_k^r(C_n))\ge n$. This proves $m_r(\mathcal{C})=6$ and~(1).

Next we prove the lower bound for $m_r(\mathcal{U})$. Since $C_5 \in \mathcal{U}$, we have $m_r(\mathcal{U}) \ge 6$. To show $m_r(\mathcal{U}) \ge r+2$, we form $G_r \in \mathcal{U}$ from a triangle $C_3$ on $\{v_1, v_2, v_3\}$ by attaching $r-2$ vertices of degree $1$ to $v_1$ (so $G_2 = C_3$). Then $n(G_r) = r+1$, $d_{G_r}(v_1) = r$, and $N_{G_r}[v_1] = V(G_r)$. The $(r+1,r)$-colorings of $G_r$ are precisely the bijections from $V(G_r)$ to $\overline{r+1}$. Since all $r+1$ colors are used, no vertex can be recolored while preserving injectivity. Hence $R_{r+1}^r(G_r)$ consists of $(r+1)!\ge6$ isolated vertices, so $m_r(\mathcal{U})\ge\max\{6,r+2\}$.

Now let $G \in \mathcal{U}$ have order $n$, and let $k \ge \max\{6, r+2\}$. By Lemma~\ref{lem:sparse}(2), every witness auxiliary graph $Q_{\mathcal{W}}$ has $\chi(Q_{\mathcal{W}}) \le \degen(Q_{\mathcal{W}}) + 1 \le \max\{r, 4\} + 1 < k$, so $V(R_k^r(G)) \neq \emptyset$ by Proposition~\ref{prop:witness}(1). Let $\alpha, \beta \in V(R_k^r(G))$ be arbitrary. If $r \ge 3$, choose witness systems $\mathcal{A}, \mathcal{B}$ with $\alpha \in V(R_k(Q_{\mathcal{A}}))$ and $\beta \in V(R_k(Q_{\mathcal{B}}))$ by Proposition~\ref{prop:witness}(2). By Lemma~\ref{lem:sparse}(2), $\chi(Q_{\mathcal{A}} \cup Q_{\mathcal{B}}) \le \degen(Q_{\mathcal{A}} \cup Q_{\mathcal{B}}) + 1 \le \max\{r+1, 4\} + 1 \le k$, so there exists a common $k$-coloring $\eta \in V(R_k(Q_{\mathcal{A}})) \cap V(R_k(Q_{\mathcal{B}}))$. Applying Lemma~\ref{lem:linear-witness}(2) to $Q_{\mathcal{A}}$ and $Q_{\mathcal{B}}$ and Proposition~\ref{prop:witness}(3) gives
\[
d_{R_k^r(G)}(\alpha, \beta) \le d_{R_k(Q_{\mathcal{A}})}(\alpha, \eta) + d_{R_k(Q_{\mathcal{B}})}(\eta, \beta) \le24n.
\]
Together with $\diam(R_k^r(G))\ge n$ in Section~\ref{sec:witness}, this proves~(2) for $r\ge3$.

Suppose now that $r = 2$, so $k \ge 6$. By Lemma~\ref{lem:overlap}, there exists a single witness system $\mathcal{W}$ of $G$ with $\alpha, \beta \in V(R_k(Q_{\mathcal{W}}))$. Let $C_\ell=w_1w_2\cdots w_\ell w_1$ be the unique cycle of $G$ and write $V(G)\setminus V(C_\ell)=\{u_1,\ldots,u_{n-\ell}\}$, where the vertices $u_1,\ldots,u_{n-\ell}$ are ordered by non-decreasing distance from $C_\ell$. Set $H_j=Q_{\mathcal{W}}[V(C_\ell)\cup\{u_1,\ldots,u_j\}]$ for $0\le j\le n-\ell$. By the proof of Lemma~\ref{lem:sparse}, we have $C_\ell\subseteq H_0\subseteq C_\ell^2$. Each $u_j$ has degree at most $2$ in $H_j$, since its neighborhood in $H_j$ is $\{p\}$ if $u_j\notin W_p$ and is contained in $\{p\}\cup(W_p\setminus\{u_j\})$ if $u_j\in W_p$, where $p$ is the parent of $u_j$ and $|W_p|\le2$.

By Lemma~\ref{lem:cycle-base}, $R_k(H_0)$ contains a path from $\alpha|_{V(C_\ell)}$ to $\beta|_{V(C_\ell)}$ of length at most $2\ell+1$ in which $w_\ell$ is recolored at most $5$ times and every other vertex of $H_0$ at most $4$ times. Applying Lemma~\ref{lem:extension} to $H=Q_{\mathcal{W}}$ and $H_0$ with $\mu=4$ and $L_0=2\ell+1$ together with Proposition~\ref{prop:witness}(3) yields
\[
d_{R_k^2(G)}(\alpha,\beta)\le 2\ell+1+4(n-\ell)\le 4n-5,
\]
since $\ell\ge3$. The lower bound $n$ and the preceding cases establish the theorem.
\end{proof}

\section{Strong \texorpdfstring{$2$}{2}-Coloring Numbers and Treewidth}\label{sec:general}

The following lemma adapts the strong $2$-reachability counting of Goetze and Ueckerdt~\cite{GoetzeUeckerdt2026} to witness auxiliary graphs.

\begin{lemma}\label{lem:scol2-degen}
Let $r\ge1$, $s_1\ge0$, and $s\ge1$ be integers, let $G$ be a graph, and let $L$ be a linear ordering of $V(G)$ in which every vertex has at most $s_1$ preceding neighbors and $|\SReach_2[G,L,x]|\le s$ for every $x\in V(G)$. Then every witness auxiliary graph of $G$ with parameter $r$ is $(s_1(r-1)+s-1)$-degenerate. In particular, if $\scol_2(G)\le s$, then every witness auxiliary graph of $G$ with parameter $r$ is $(s-1)r$-degenerate.
\end{lemma}
\begin{proof}
Let $\mathcal W$ be a witness system of $G$ with parameter $r$. Delete the vertices in the reverse order of $L$. Consider a vertex $x$ just before its deletion. Every remaining neighbor of $x$ in $Q_{\mathcal W}$ either belongs to $\SReach_2[G,L,x]\setminus\{x\}$ or belongs to a witness set containing $x$ centered at a preceding neighbor of $x$. Each such center contributes at most $r-1$ additional vertices. Thus the remaining degree of $x$ is at most $s-1+s_1(r-1)$, as desired.
\end{proof}

\begin{proof}[Proof of Theorem~\ref{thm:scol2}]
By Lemma~\ref{lem:scol2-degen}, every witness auxiliary graph of $G$ with parameter $r$ is $d$-degenerate. For $r=1$ use Theorem~\ref{thm:ordinary}(1)--(4) directly, and for $r=2$ use the common witness system from Lemma~\ref{lem:overlap} together with Proposition~\ref{prop:witness}(1) and~(3) and Theorem~\ref{thm:ordinary}(1)--(4). For $r\ge3$, every witness auxiliary graph of $G$ with parameter $2r-2$ is $\Lambda$-colorable by Lemma~\ref{lem:scol2-degen}. The desired bounds follow from Lemma~\ref{lem:batches} and Theorem~\ref{thm:ordinary}(1)--(4), noting that $\Lambda\le2d+2$.
\end{proof}

To reduce the coefficient of $r$ in the upper bound on $m_r(\mathcal{K})$ from $2$ to $3/2$, we prove a sharper degeneracy bound for auxiliary graphs defined by neighborhood subsets of bounded size. For every integer $r \ge 2$, define
\[
d_r =
\begin{cases}
\dfrac{3r}{2}, & \text{if } r \ge 4 \text{ is even},\\[6pt]
\left\lfloor \dfrac{3r}{2} \right\rfloor + 1, & \text{if } r = 2 \text{ or } r \ge 3 \text{ is odd}.
\end{cases}
\]

\begin{lemma}\label{lem:k4-degen}
Let $r\ge2$ be an integer and $G\in\mathcal{K}$. Suppose that $\mathcal{J}=(J_v)_{v\in V(G)}$ satisfies
$J_v\subseteq N_G(v)$ and $|J_v|\le r$ for every $v\in V(G)$. Then the auxiliary graph
\[
Q(G,\mathcal{J})
=
\left(
V(G),\,
E(G)\cup\bigcup_{v\in V(G)}\binom{J_v}{2}
\right)
\]
satisfies $\degen\bigl(Q(G,\mathcal{J})\bigr)\le d_r$.

\end{lemma}

\begin{proof}
Set $d^* = d_r$ and $Q = Q(G, \mathcal{J})$, and note that $r + 2 \le d^*$ for every $r \ge 2$. The proof is by induction on $n(G)$. If $n(G)=1$, then $Q$ is edgeless and $\degen(Q)=0\le d^*$. Assume now that $n(G) \ge 2$. Since $G \in \mathcal{K}$, we have $\tw(G) \le 2$, hence $\degen(G) \le 2$ and $\delta(G) \le 2$.

First suppose $\delta(G) \le 1$, and pick $w \in V(G)$ with $d_G(w) \le 1$. If $d_G(w) = 0$, then $d_Q(w) = 0 \le d^*$. If $N_G(w) = \{u\}$, then $N_Q(w) \subseteq \{u\} \cup (J_u \setminus \{w\})$ when $w \in J_u$ and $N_Q(w) = \{u\}$ otherwise, so $d_Q(w) \le r \le d^*$. Let $G'=G-w$, and define $\mathcal{J}'=(J'_z)_{z\in V(G')}$ by $J'_z=J_z\setminus\{w\}$ for each $z\in V(G')$. Then $G'\in\mathcal{K}$, and $J'_z\subseteq N_{G'}(z)$ since $N_{G'}(z)=N_G(z)\setminus\{w\}$. Since $|J_w| \le d_G(w) \le 1$, we have $\binom{J_w}{2} = \emptyset$ and hence $Q - w = Q(G', \mathcal{J}')$. By the induction hypothesis, $\degen(Q - w) \le d^*$, and prepending $w$ to a deletion ordering of $Q - w$ yields $\degen(Q) \le d^*$.

Suppose now that $\delta(G)=2$. Define $V_2=\{v\in V(G):d_G(v)=2\}$ and $V_{\ge3}=\{v\in V(G):d_G(v)\ge3\}$. For any $w \in V_2$ with $N_G(w) = \{u, v\}$, we obtain $G'$ from $G - w$ by adding the edge $uv$ if $uv \notin E(G)$. If $uv\in E(G)$, then $G'=G-w$. Otherwise, $G'$ is isomorphic to the graph obtained by contracting $uw$. Thus $G'$ is a minor of $G$ and hence belongs to $\mathcal{K}$. Define $\mathcal{J}'=(J'_z)_{z\in V(G')}$ by $J'_z = J_z \setminus \{w\}$ for every $z \in V(G')$. Clearly $J'_z \subseteq N_{G'}(z)$ and $|J'_z| \le |J_z|$. Since the only possible edge in $\binom{J_w}{2}$ is $uv \in E(G')$, we have $Q - w \subseteq Q(G', \mathcal{J}')$. In particular, whenever some $w \in V_2$ satisfies $d_Q(w) \le d^*$, $\degen(Q - w) \le \degen(Q(G', \mathcal{J}')) \le d^*$ by the induction hypothesis, and hence $\degen(Q) \le d^*$.

Note that every auxiliary edge incident with $w$ in $Q$ arises from $J_u$ or $J_v$ for any $w \in V_2$ with $N_G(w) = \{u, v\}$. If $w\notin J_u$ or $w\notin J_v$, say $w\notin J_v$ by symmetry, then $N_Q(w)=\{u,v\}$ if $w\notin J_u$, and $N_Q(w)\subseteq \{u,v\}\cup\bigl(J_u\setminus\{w\}\bigr)$ with $\bigl|J_u\setminus\{w\}\bigr|=|J_u|-1$ if $w\in J_u$. In either case $d_Q(w) \le \max\{2, |J_u| + 1\} \le r + 1 \le d^*$. Thus we may assume that every $w \in V_2$ satisfies $w \in J_u \cap J_v$ for its two neighbors $u, v$. Next we suppose that two vertices $w,z\in V_2$ are adjacent. Let $u$ be the neighbor of $w$ other than $z$ so that $N_G(w)=\{u,z\}$. By the assumption above, we have $w\in J_u\cap J_z$. Since $z\in V_2$, $|J_z|\le d_G(z)=2$ and hence $|J_z\setminus\{w\}|\le1$. Every neighbor of $w$ in $Q$ belongs to $\{u,z\}\cup(J_u\setminus\{w\})\cup(J_z\setminus\{w\})$. Therefore, $d_Q(w)\le 2+(|J_u|-1)+1=|J_u|+2\le r+2\le d^*$.

Now we assume that $V_2$ is an independent set. Since $\delta(G) = 2$, the set $V_{\ge 3}$ is nonempty. We use the structural reduction of Lih, Wang, and Zhu~\cite{LihWangZhu2003}. The same reduction is stated in Lemma~2.1 of Song et al.~\cite{SongFanChenSunLai2014}. For each vertex $w\in V_2$, contract one of its incident edges and replace any resulting parallel edges by a single edge. Let $H$ be the resulting simple graph with vertex set $V_{\ge3}$. Two distinct vertices $u,x\in V_{\ge3}$ are adjacent in $H$ if and only if either $ux\in E(G)$ or there exists a vertex $w\in V_2$ such that $N_G(w)=\{u,x\}$. Because $H$ is a minor of $G \in \mathcal{K}$, we have $H \in \mathcal{K}$ and hence $\degen(H) \le 2$, so there exists a vertex $u \in V_{\ge 3}$ with $d_H(u) \le 2$; note that $N_H(u)$ is nonempty. Choose any $z\in N_G(u)$. If $z\in V_{\ge3}$, then $z\in N_H(u)$. If $z\in V_2$, let $x'$ be the neighbor of $z$ other than $u$. Since $V_2$ is independent and $G$ is simple, we have $x'\in V_{\ge3}\setminus\{u\}$. By the definition of $H$, the vertices $u$ and $x'$ are adjacent in $H$, so $x'\in N_H(u)$. For each $x\in N_H(u)$, let $M(u,x)=\{w\in V_2:N_G(w)=\{u,x\}\}$. Since $V_2$ is independent, $N_G(u)$ is the disjoint union of $N_G(u)\cap N_H(u)$ and the sets $M(u,x)$ for $x\in N_H(u)$. Moreover, $M(u,x)\subseteq J_u\cap J_x$ for every $x\in N_H(u)$: every $w\in M(u,x)$ has $N_G(w)=\{u,x\}$, so $w\in J_u\cap J_x$ by the assumption above.

Suppose first that $N_H(u)=\{x\}$. Then every neighbor of $u$ in $G$ is either $x$ or a vertex in $M(u,x)$, and hence $N_G(u)\subseteq\{x\}\cup M(u,x)$. Since $d_G(u)\ge3$, we have $|M(u,x)|\ge2$. Fix a vertex $w\in M(u,x)$. Because $J_u \subseteq N_G(u) \subseteq \{x\} \cup M(u, x) \subseteq \{x\} \cup J_x$, we have $J_u \setminus \{w\} \subseteq \{x\} \cup (J_x \setminus \{w\})$, and hence
\[
N_Q(w) \subseteq \{u, x\} \cup (J_u \setminus \{w\}) \cup (J_x \setminus \{w\}) = \{u, x\} \cup (J_x \setminus \{w\}).
\]
Since $w \in J_x$, this gives $d_Q(w) \le 2 + (|J_x| - 1) = |J_x| + 1 \le r + 1 \le d^*$.

Otherwise $N_H(u) = \{x, y\}$ with $x \neq y$. Set $n_x = |M(u, x)|$, $n_y = |M(u, y)|$, $b_x = |J_u \cap \{x\}|, b_y = |J_u \cap \{y\}| \in \{0, 1\}$, and $a_x = n_x + b_x$, $a_y = n_y + b_y$. Since $d_G(u) \ge 3$, we have $n_x + n_y \ge 1$. Because $M(u, x) \cup M(u, y) \subseteq J_u \subseteq N_G(u)$, the set $J_u$ is the disjoint union of $J_u \cap \{x\}$, $M(u, x)$, $J_u \cap \{y\}$, and $M(u, y)$, so $a_x + a_y = |J_u|$. For any $w \in M(u, x)$, since $J_u \cap \{x\} \subseteq \{x\}$ and $M(u, x) \setminus \{w\} \subseteq J_x \setminus \{w\}$, we obtain
\[
N_Q(w) \subseteq \{u, x\} \cup (J_x \setminus \{w\}) \cup (J_u \cap \{y\}) \cup M(u, y).
\]
Since $w \in J_x$ and $u \in J_x \setminus \{w\}$ whenever $u \in J_x$, we have $|\{u, x\} \cup (J_x \setminus \{w\})| \le |J_x| + 1 - \mathbf{1}_{\{u \in J_x\}}$ (where $\mathbf{1}_E$ equals $1$ if $E$ holds and $0$ otherwise), and hence
\[
d_Q(w) \le |J_x| + 1 + a_y - \mathbf{1}_{\{u \in J_x\}}.
\]
Symmetrically, any $w' \in M(u, y)$ satisfies $d_Q(w') \le |J_y| + 1 + a_x - \mathbf{1}_{\{u \in J_y\}}$. We have two cases according to $r$.

\emph{Case 1:} $r = 2$ or $r \ge 3$ is odd, so $d^* = \lfloor 3r/2 \rfloor + 1$. Without loss of generality assume $n_x \ge n_y$, so $n_x \ge 1$. If $a_x \ge a_y$, pick $w^* \in M(u, x)$ and set $z = x$. Then $a_y \le \lfloor |J_u|/2 \rfloor$. Otherwise $a_x < a_y$, which together with $n_x \ge n_y$ and $b_x, b_y \in \{0, 1\}$ forces $n_y = n_x \ge 1$. Pick $w^* \in M(u, y)$ and set $z = y$, so $a_x \le \lfloor |J_u|/2 \rfloor$. In both cases, $d_Q(w^*) \le |J_z| + 1 + \lfloor |J_u|/2 \rfloor$. Thus $d_Q(w^*)\le r+1+\lfloor r/2\rfloor=d^*$.

\emph{Case 2:} $r = 2\nu \ge 4$ is even, so $\nu \ge 2$ and $d^* = 3\nu$. Without loss of generality assume $a_x \ge a_y$. If $n_x = 0$, then $a_x = b_x \le 1$ and $n_y \ge 1$. Choose $w' \in M(u, y)$. Then $d_Q(w') \le |J_y| + 1 + a_x \le 2\nu + 2 \le 3\nu = d^*$. Assume henceforth that $n_x \ge 1$.

Since $a_y\le \nu$, we distinguish two cases. If $a_y \le \nu - 1$, then any $w \in M(u, x)$ satisfies $d_Q(w) \le 2\nu + 1 + (\nu - 1) = 3\nu = d^*$. Otherwise $a_x = a_y = \nu$, so $n_x, n_y \ge 1$. If $u \in J_x$, then any $w \in M(u, x)$ satisfies $d_Q(w) \le 2\nu + 1 + \nu - 1 = 3\nu = d^*$. If $u \in J_y$, then any $w' \in M(u, y)$ satisfies $d_Q(w') \le 3\nu = d^*$. It remains to consider the case $u\notin J_x\cup J_y$. Every auxiliary edge of $Q$ incident with $u$ arises from a set $J_z$ with $z\in M(u,x)\cup M(u,y)$. For $z\in M(u,x)$, we have $J_z\subseteq\{u,x\}$, while for $z\in M(u,y)$, we have $J_z\subseteq\{u,y\}$. Consequently,
\[
N_Q(u)\subseteq\{x,y\}\cup M(u,x)\cup M(u,y),
\]
and hence
\[
d_Q(u) \le 2 + n_x + n_y \le 2 + a_x + a_y = 2\nu + 2 \le 3\nu = d^*.
\]
Pick $w \in M(u, x)$. Since $d_Q(w) \le 2\nu + 1 + \nu = 3\nu + 1$ and $uw \in E(G) \subseteq E(Q)$, we have $d_{Q - u}(w) \le 3\nu = d^*$. Obtain $G'$ from $G-w$ by adding the edge $ux$ if $ux\notin E(G)$, and define $\mathcal{J}'=(J'_z)_{z\in V(G')}$ by $J'_z=J_z\setminus\{w\}$ for every $z\in V(G')$. Since $u\in V(G')$, we have $Q - \{u, w\} \subseteq Q - w \subseteq Q(G', \mathcal{J}')$. By the induction hypothesis, $\degen(Q - \{u, w\}) \le \degen(Q(G', \mathcal{J}')) \le d^*$. Deleting $u$ and then $w$ before a deletion ordering of $Q - \{u, w\}$ in which each vertex has at most $d^*$ later neighbors yields $\degen(Q) \le d^*$. This completes the proof.
\end{proof}

We remark that the uniform degeneracy bound $\degen(Q_{\mathcal{W}}) \le d_r$ of Lemma~\ref{lem:k4-degen} is sharp for every integer $r \ge 2$. For $r = 2$, $C_5 \in \mathcal{K}$ has $Q_{\mathcal{W}} = C_5^2 \cong K_5$ with $\degen(K_5) = 4 = d_2$. For odd $r = 2\nu + 1 \ge 3$ ($\nu \ge 1$), take the $4$-cycle $v_1 v_2 v_3 v_4 v_1$ (indices modulo $4$) and, for each $i$, add a set $M_i$ of $\nu$ vertices of degree $2$ adjacent to $v_i$ and $v_{i+1}$. Consider the tree decomposition of $C_4$ with adjacent bags $\{v_1,v_2,v_3\}$ and $\{v_1,v_3,v_4\}$. For each $w\in M_i$, attach a leaf bag $\{v_i,v_{i+1},w\}$ to a bag containing both $v_i$ and $v_{i+1}$. This gives a tree decomposition of the resulting graph $G$ of width $2$, so $G\in\mathcal{K}$. Set $W_{v_i}=M_{i-1}\cup M_i\cup\{v_{i-1}\}$, which has size $2\nu+1=r$, and $W_w=\{v_i,v_{i+1}\}$ for each $w\in M_i$. These sets form a witness system $\mathcal W$. In $Q_{\mathcal W}$, the neighborhood of each $w\in M_i$ is $\{v_{i-1},v_i,v_{i+1}\}\cup M_{i-1}\cup(M_i\setminus\{w\})\cup M_{i+1}$. Since $v_i\in W_{v_{i+1}}$ and $v_i\notin W_{v_{i-1}}$, the neighborhood of $v_i$ is $\{v_{i-1},v_{i+1}\}\cup M_{i-1}\cup M_i\cup M_{i+1}$. Thus $Q_{\mathcal W}$ is $(3\nu+2)$-regular. Hence $\degen(Q_{\mathcal{W}}) = 3\nu + 2 = \lfloor 3r/2 \rfloor + 1 = d_r$. Finally, for even $r \ge 4$, the graph $G_r^* \in \mathcal{K}$ constructed in the proof of Theorem~\ref{thm:treewidth-k4} below satisfies $\Delta(G_r^*) \le r$, so its unique witness system is given by $W_v = N_{G_r^*}(v)$ and $Q_{\mathcal{W}} = (G_r^*)^2$. As shown in that proof, $(G_r^*)^2$ contains a clique of size $3r/2 + 1$, so $\degen((G_r^*)^2) \ge 3r/2 = d_r$, and hence $\degen((G_r^*)^2) = d_r$ by Lemma~\ref{lem:k4-degen}.

For the lower bounds in Theorem~\ref{thm:treewidth-k4}, we use the extremal $K_4$-minor-free graphs of Song et al.~\cite{SongFanChenSunLai2014} and Lih, Wang, and Zhu~\cite{LihWangZhu2003}.

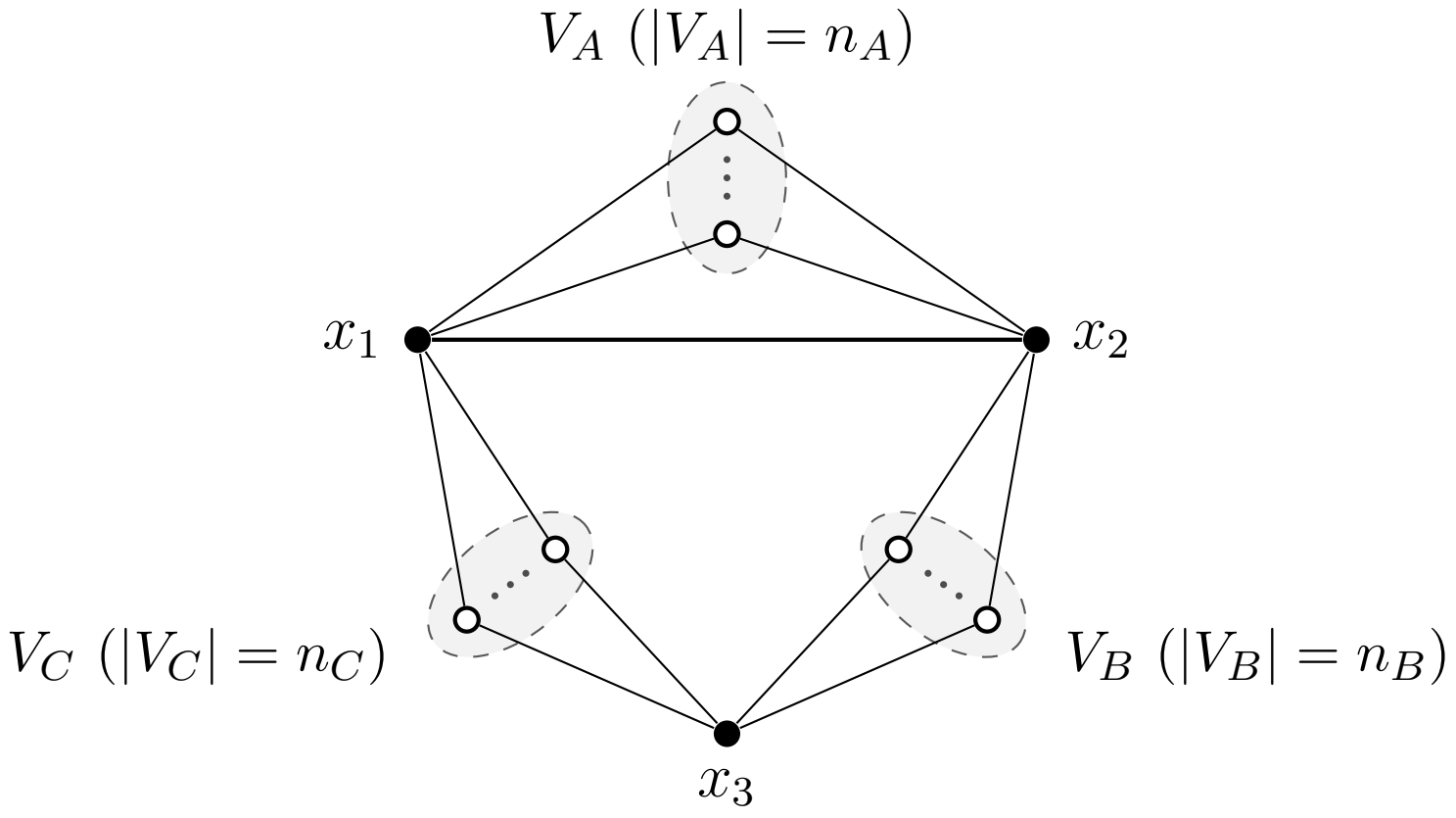
\begin{figure}[htbp]
\centering
\begin{tikzpicture}[
    scale=0.95,
    main/.style={circle, fill=black, inner sep=1.8pt},
    deg2/.style={circle, draw=black, fill=white, thick, inner sep=1.6pt},
    setbox/.style={dashed, draw=black!65, fill=black!5}
]
    \node[main, label=left:$x_1$] (x1) at (-2.2, 0.8) {};
    \node[main, label=right:$x_2$] (x2) at (2.2, 0.8) {};
    \node[main, label=below:$x_3$] (x3) at (0, -2.0) {};

    \draw[setbox] (0, 1.95) ellipse [x radius=0.42, y radius=0.68];
    \draw[setbox, rotate around={-38:(1.54,-0.94)}] (1.54, -0.94) ellipse [x radius=0.68, y radius=0.38];
    \draw[setbox, rotate around={38:(-1.54,-0.94)}] (-1.54, -0.94) ellipse [x radius=0.68, y radius=0.38];

    \node[deg2] (a1) at (0, 1.55) {};
    \node[deg2] (a2) at (0, 2.35) {};
    \node[deg2] (b1) at (1.22, -0.69) {};
    \node[deg2] (b2) at (1.85, -1.19) {};
    \node[deg2] (c1) at (-1.22, -0.69) {};
    \node[deg2] (c2) at (-1.85, -1.19) {};

    \foreach \p in {(0,1.82),(0,1.95),(0,2.08),
                    (1.43,-0.86),(1.54,-0.94),(1.65,-1.02),
                    (-1.43,-0.86),(-1.54,-0.94),(-1.65,-1.02)}
        \fill[black!70] \p circle (0.7pt);

    \draw[thick] (x1) -- (x2);
    \draw (x1) -- (a1) -- (x2) (x1) -- (a2) -- (x2);
    \draw (x2) -- (b1) -- (x3) (x2) -- (b2) -- (x3);
    \draw (x3) -- (c1) -- (x1) (x3) -- (c2) -- (x1);

    \node at (0, 2.95) {\small $V_A\ (|V_A|=n_A)$};
    \node[anchor=west] at (2.25, -1.45) {\small $V_B\ (|V_B|=n_B)$};
    \node[anchor=east] at (-2.25, -1.45) {\small $V_C\ (|V_C|=n_C)$};
\end{tikzpicture}
\caption{The extremal $K_4$-minor-free graph $G_r^*$ ($r\ge4$), with $n_A=\lfloor(r-1)/2\rfloor$ and $n_B=n_C=\lfloor r/2\rfloor$. The set $U=V_A\cup V_B\cup V_C\cup\{x_1,x_2\}$ induces a clique of order $\lfloor 3r/2\rfloor+1$ in $(G_r^*)^2$, while no vertex of $V_A$ is at distance at most $2$ from $x_3$.}
\label{fig:k4-extremal}
\end{figure}

\begin{proof}[Proof of Theorem~\ref{thm:treewidth-k4}]
Since $\scol_2(G) \le \tw(G) + 1 \le t + 1$ for every $G \in \mathcal{T}_t$, Theorem~\ref{thm:scol2}(1) gives $m_r(\mathcal{T}_t) \le tr + 2$. For $r = 1$, the complete graph $K_{t+1} \in \mathcal{T}_t$ has $R_{t+1}(K_{t+1})$ consisting of $(t+1)! \ge 6$ isolated vertices, so $m_1(\mathcal{T}_t) = t+2$; this recovers the classical bound $m(G) \le \degen(G)+2$, which is attained by $K_{t+1}$~\cite{CerecedaVanDenHeuvelJohnson2008}.

For every $r \ge 2$, Lemma~\ref{lem:k4-degen} shows that every witness auxiliary graph of a graph $G \in \mathcal{K}$ with parameter $r$ is $d_r$-degenerate, so Proposition~\ref{prop:conn} immediately yields $m_r(\mathcal{K}) \le d_r + 2$.

For $r = 2$, since $C_5 \in \mathcal{K}$, $m_2(\mathcal{K}) \ge 6 = d_2 + 2$ by Theorem~\ref{thm:unicyclic}, and hence $m_2(\mathcal{K}) = 6 = \chi_2(\mathcal{K}) + 1$.

For $r = 3$, let $G_3^*$ be obtained from the $5$-cycle $v_1 v_2 v_3 v_4 v_5 v_1$ by adding a vertex $u$ adjacent to $v_1$ and $v_3$. A tree decomposition over a $4$-vertex path with consecutive bags $\{v_1, v_3, v_2\}, \{v_1, v_3, u\}, \{v_1, v_3, v_4\}, \{v_1, v_4, v_5\}$ has width $2$, so $G_3^* \in \mathcal{K}$. Since $\Delta(G_3^*) = 3$ and $(G_3^*)^2 \cong K_6$, we have $R_6^3(G_3^*) = R_6(K_6)$, which consists of $6! = 720$ isolated vertices. Thus $m_3(\mathcal{K}) \ge 7 = d_3 + 2$, giving $m_3(\mathcal{K}) = 7 = \chi_3(\mathcal{K}) + 1$.

For $r \ge 4$, set $n_A = \lfloor (r-1)/2 \rfloor \ge 1$ and $n_B = n_C = \lfloor r/2 \rfloor \ge 2$, so $n_A + n_B = n_A + n_C = r - 1$ and $n_A + n_B + n_C + 2 = \lfloor 3r/2 \rfloor + 1$. Let $G_r^*$ have vertex set the disjoint union $\{x_1, x_2, x_3\} \cup V_A \cup V_B \cup V_C$ with $|V_A| = n_A$, $|V_B| = n_B$, and $|V_C| = n_C$, and edges consisting of $x_1x_2$ together with all edges between $V_A$ and $\{x_1, x_2\}$, between $V_B$ and $\{x_2, x_3\}$, and between $V_C$ and $\{x_3, x_1\}$ (see Figure~\ref{fig:k4-extremal}). Taking a central bag $\{x_1, x_2, x_3\}$ and attaching leaf bags $N_{G_r^*}(y) \cup \{y\}$ for each $y \in V_A \cup V_B \cup V_C$ gives a tree decomposition of width $2$, so $G_r^* \in \mathcal{K}$.

Observe that $d_{G_r^*}(x_1) = n_A + n_C + 1 = r$, $d_{G_r^*}(x_2) = n_A + n_B + 1 = r$, $d_{G_r^*}(x_3) = n_B + n_C = 2\lfloor r/2 \rfloor \le r$, and $d_{G_r^*}(y) = 2 < r$ for every $y \in V_A \cup V_B \cup V_C$. Hence $\min\{d_{G_r^*}(v), r\} = d_{G_r^*}(v)$ for every $v \in V(G_r^*)$, and therefore $R_{k'}^r(G_r^*) = R_{k'}((G_r^*)^2)$ for all $k' \ge 1$. Set $U = V_A \cup V_B \cup V_C \cup \{x_1, x_2\}$ and $k = |U| = \lfloor 3r/2 \rfloor + 1 \ge 7$. The sets $N_{G_r^*}[x_1] = U \setminus V_B$, $N_{G_r^*}[x_2] = U \setminus V_C$, and $N_{G_r^*}(x_3) = V_B \cup V_C$ are cliques in $(G_r^*)^2$, and every pair of distinct vertices in $U$ belongs to at least one of them, so $U$ induces a complete subgraph of order $k$ in $(G_r^*)^2$. Moreover, no vertex of $V_A$ is at distance at most $2$ from $x_3$ in $G_r^*$, so $N_{(G_r^*)^2}(x_3) = U \setminus V_A$. Since $n_A \ge 1$, every bijection $\theta : U \to \bar{k}$ extends to a $k$-coloring of $(G_r^*)^2$ by assigning $x_3$ any color in $\theta(V_A)$. On the other hand, in any $k$-coloring of $(G_r^*)^2$ the $k$-clique $U$ receives all $k$ colors, so no vertex of $U$ can be recolored in a single step. Consequently, any two colorings in the same component of $R_k^r(G_r^*)$ agree on $U$, so $R_k^r(G_r^*)$ has at least $k!\ge7!$ components. Thus $R_k^r(G_r^*)$ is disconnected and $m_r(\mathcal{K}) \ge k + 1 = \lfloor 3r/2 \rfloor + 2 = \chi_r(\mathcal{K}) + 1$. When $r \ge 4$ is even, this matches $d_r + 2 = 3r/2 + 2$, whereas when $r \ge 5$ is odd, we obtain $\lfloor 3r/2 \rfloor + 2 \le m_r(\mathcal{K}) \le d_r + 2 = \lfloor 3r/2 \rfloor + 3$.
\end{proof}

For $K_4$-minor-free graphs, Lemma~\ref{lem:k4-degen} yields the following diameter bounds, which recover those of Theorem~\ref{thm:scol2} with $s=3$ when $r=2$ and improve them when $r\ge3$.

\begin{corollary}\label{cor:k4-diam}
There exist absolute constants $C', C'' \ge 1$ with the following property. Given an integer $r\ge2$ and a graph $G\in\mathcal{K}$ of order $n$, let $d_r$ be as defined before Lemma~\ref{lem:k4-degen}, and for each integer $k$, put $b_r(k)=2$ if $k\ge3r-2$ and $b_r(k)=3r-1$ otherwise. Then:
\begin{enumerate}
\item[(1)] For every integer $k \ge d_r + 2$, we have
\[
\diam\bigl(R_k^r(G)\bigr) \le
\begin{cases}
(C' n)^5, & \text{if } r = 2,\\
b_r(k)(C' n)^{d_r+1}, & \text{if } r \ge 3.
\end{cases}
\]
\item[(2)] For every integer $k \ge \frac{3}{2}(d_r+1)$, we have
\[
\diam\bigl(R_k^r(G)\bigr) \le
\begin{cases}
C'' n^2, & \text{if } r = 2,\\
b_r(k)C'' n^2, & \text{if } r \ge 3.
\end{cases}
\]
\item[(3)] For every integer $k \ge 2d_r + 2$, we have
\[
\diam\bigl(R_k^r(G)\bigr) \le
\begin{cases}
5n, & \text{if } r = 2,\\
2(d_r + 1)n, & \text{if } r \ge 3.
\end{cases}
\]
\end{enumerate}
\end{corollary}

\begin{proof}
For $r=2$, Lemma~\ref{lem:k4-degen} gives $\degen(Q_{\mathcal W})\le d_2=4$ for every witness system $\mathcal W$ of $G$, so applying Proposition~\ref{prop:witness}(3) and Theorem~\ref{thm:ordinary}(2)--(4) to the common witness auxiliary graph from Lemma~\ref{lem:overlap} yields the stated bounds. For $r\ge3$, Lemma~\ref{lem:k4-degen} gives $\degen(Q_{\mathcal W})\le d_r$ for parameter $r$ and $\degen(Q_{\mathcal W'})\le d_{2r-2}=3r-3$ for parameter $2r-2$, so $Q_{\mathcal W'}$ is $(3r-2)$-colorable. Applying Lemma~\ref{lem:batches} with $d=d_r$ and $\Lambda=3r-2$ together with Theorem~\ref{thm:ordinary}(2)--(4) yields~(1)--(3), since $2d_r+2\ge3r-2$ for all $r\ge3$. Note also that $b_r(k)=2$ already holds for $r=3$ and all $k\ge d_3+2=7$.
\end{proof}

\begin{lemma}\label{lem:witness-tw}
Let $r\ge1$ be an integer, $G$ a graph, and $\mathcal W$ a witness system of $G$ with parameter $r$. Then $\tw(Q_{\mathcal W})\le r(\tw(G)+1)-1$.
\end{lemma}

\begin{proof}
Let $(T,(X_u)_{u\in V(T)})$ be a tree decomposition of $G$ of minimum width. For each nonempty $W_v$, choose $y_v\in W_v$ and set $W_v^-=W_v\setminus\{y_v\}$. For an empty $W_v$, set $W_v^-=\emptyset$. Replace every bag $X_u$ by $X'_u=X_u\cup\bigcup_{v\in X_u}W_v^-$. Each new bag has size at most $r|X_u|$. Every original edge still has both ends in some bag. For an added edge with both ends in $W_v^-$, both ends lie in every expanded bag $X'_u$ with $v\in X_u$. An added edge incident with $y_v$ has both ends in an expanded bag whose original bag contains $v$ and $y_v$. For each vertex $w$, the expanded bags containing $w$ correspond to the union of the original subtrees for $w$ and all vertices $v$ with $w\in W_v^-$. Since $vw\in E(G)$, each of the latter subtrees intersects the original subtree for $w$. Hence the union is connected.
\end{proof}

\begin{corollary}\label{cor:dynamic-tw}
Let $t \ge 0$ be an integer and $G$ be a graph of order $n$ with $\tw(G) \le t$. For every integer $k \ge 2t + 3$, the reconfiguration graph $R_k^2(G)$ is nonempty and connected, and $\diam\bigl(R_k^2(G)\bigr) \le 2(n^2 + n)$.
\end{corollary}

\begin{proof}
By Lemma~\ref{lem:witness-tw}, every witness auxiliary graph $Q_{\mathcal{W}}$ of $G$ with parameter $2$ satisfies $\degen(Q_{\mathcal{W}}) \le \tw(Q_{\mathcal{W}}) \le 2(t + 1) - 1 = 2t + 1$, so $k \ge \tw(Q_{\mathcal{W}}) + 2$. By Theorem~\ref{thm:ordinary}(1) and Proposition~\ref{prop:witness}(1), $R_k^2(G)$ is nonempty. Let $\alpha, \beta \in V(R_k^2(G))$, and choose a common witness system $\mathcal{W}$ of $G$ by Lemma~\ref{lem:overlap}. Applying Theorem~\ref{thm:ordinary}(1) and the treewidth bound therein to $Q_{\mathcal{W}}$ together with Proposition~\ref{prop:witness}(3) yields $d_{R_k^2(G)}(\alpha, \beta) \le 2(n^2 + n)$.
\end{proof}

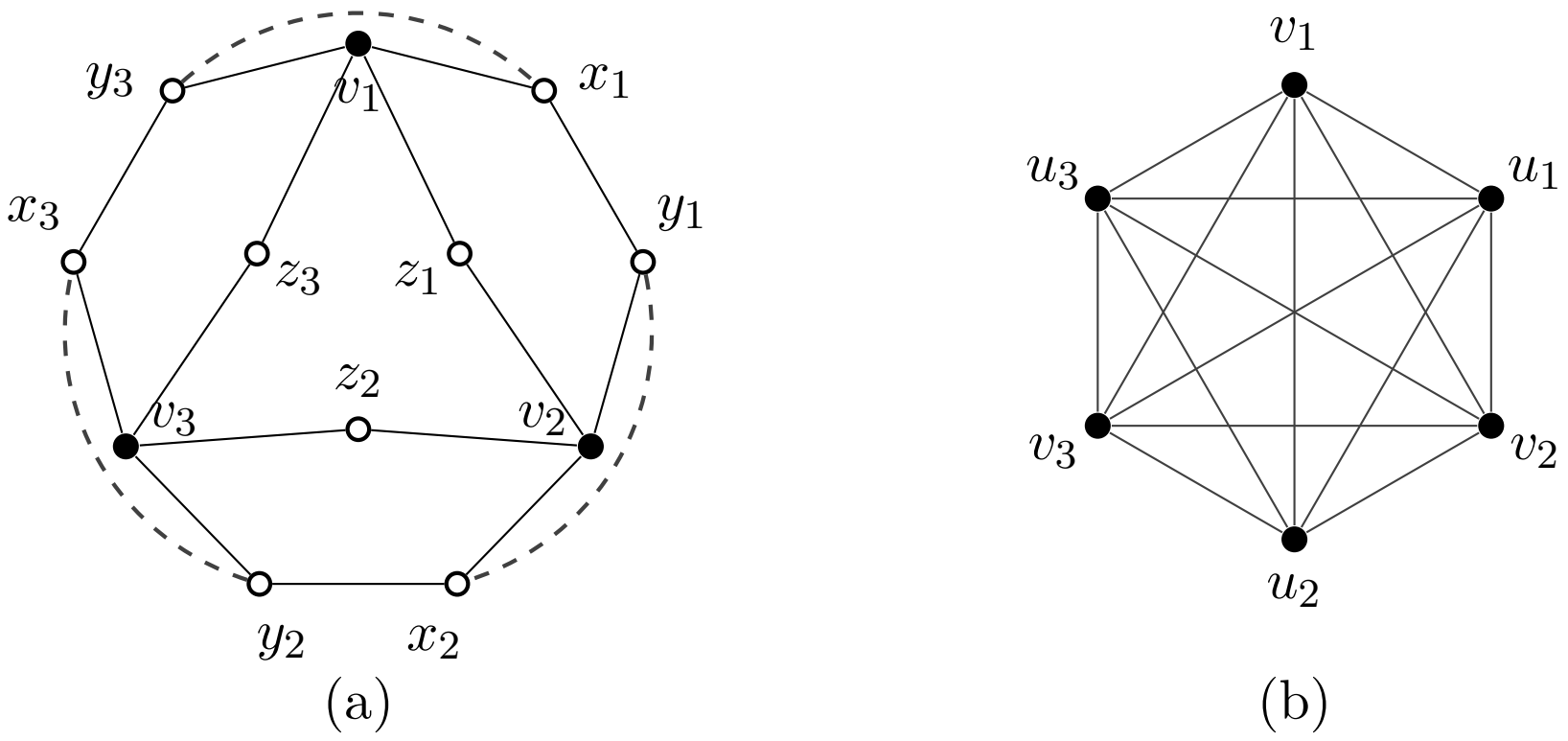
\begin{figure}[htbp!]
\centering
\begin{tikzpicture}[
    scale=0.95,
    main/.style={circle, fill=black, inner sep=1.8pt},
    deg2/.style={circle, draw=black, fill=white, thick, inner sep=1.5pt},
    wit/.style={dashed, thick, black!75}
]
    \node[main] (v1) at (90:1.95) {};
    \node[main] (v2) at (-30:1.95) {};
    \node[main] (v3) at (210:1.95) {};

    \node[deg2] (z1) at (30:0.85) {};
    \node[deg2] (z2) at (-90:0.85) {};
    \node[deg2] (z3) at (150:0.85) {};

    \node[deg2] (x1) at (50:2.10) {};
    \node[deg2] (y1) at (10:2.10) {};
    \node[deg2] (x2) at (-70:2.10) {};
    \node[deg2] (y2) at (-110:2.10) {};
    \node[deg2] (x3) at (170:2.10) {};
    \node[deg2] (y3) at (130:2.10) {};

    \draw (v1) -- (z1) -- (v2) -- (z2) -- (v3) -- (z3) -- (v1);
    \draw (v1) -- (x1) -- (y1) -- (v2) -- (x2) -- (y2) -- (v3) -- (x3) -- (y3) -- (v1);

    \draw[wit] (y3) to[bend left=42] (x1);
    \draw[wit] (y1) to[bend left=42] (x2);
    \draw[wit] (y2) to[bend left=42] (x3);

    \node[font=\small] at (90:1.58) {$v_1$};
    \node[font=\small] at (-30:1.55) {$v_2$};
    \node[font=\small] at (210:1.55) {$v_3$};
    \node[font=\small] at (30:0.50) {$z_1$};
    \node[font=\small] at (-90:0.50) {$z_2$};
    \node[font=\small] at (150:0.50) {$z_3$};
    \node[font=\small] at (43:2.46) {$x_1$};
    \node[font=\small] at (17:2.46) {$y_1$};
    \node[font=\small] at (-77:2.46) {$x_2$};
    \node[font=\small] at (-103:2.46) {$y_2$};
    \node[font=\small] at (163:2.46) {$x_3$};
    \node[font=\small] at (137:2.46) {$y_3$};
    \node[font=\small] at (0, -2.85) {(a)};

    \begin{scope}[xshift=6.8cm]
        \node[main] (mv1) at (90:1.65) {};
        \node[main] (mu1) at (30:1.65) {};
        \node[main] (mv2) at (-30:1.65) {};
        \node[main] (mu2) at (-90:1.65) {};
        \node[main] (mv3) at (210:1.65) {};
        \node[main] (mu3) at (150:1.65) {};

        \foreach \a/\b in {mv1/mu1, mv1/mv2, mv1/mu2, mv1/mv3, mv1/mu3,
                           mu1/mv2, mu1/mu2, mu1/mv3, mu1/mu3,
                           mv2/mu2, mv2/mv3, mv2/mu3,
                           mu2/mv3, mu2/mu3,
                           mv3/mu3}
            \draw[black!75] (\a) -- (\b);

        \node[font=\small] at (90:2.02) {$v_1$};
        \node[font=\small] at (30:2.02) {$u_1$};
        \node[font=\small] at (-30:2.02) {$v_2$};
        \node[font=\small] at (-90:2.02) {$u_2$};
        \node[font=\small] at (210:2.02) {$v_3$};
        \node[font=\small] at (150:2.02) {$u_3$};
        \node[font=\small] at (0, -2.85) {(b)};
    \end{scope}
\end{tikzpicture}
\caption{(a) The graph $G\in\mathcal{K}$ achieving $\tw(Q_{\mathcal{W}})=5$ for the unique common witness system $\mathcal{W}$ of $(\alpha,\beta)$, with the witness edges $x_iy_{i-1}$ from $W_{v_i}$ shown dashed. (b) The resulting $K_6$ minor obtained from $Q_{\mathcal{W}}$ by deleting $z_1,z_2,z_3$ and contracting each edge $x_iy_{i-1}$ to $u_i$.}
\label{fig:tw5-tight}
\end{figure}

For every $t\ge2$, Corollary~\ref{cor:dynamic-tw} lowers the sufficient color threshold for a quadratic diameter bound on $\mathcal T_t$ with $r=2$ from the value $3t+2$ given by Theorem~\ref{thm:scol2}(2) with $s=t+1$ to $2t+3$. In particular, this quadratic diameter bound holds whenever $k\ge7$ for $G\in\mathcal K$, improving the threshold $k\ge8$ of Corollary~\ref{cor:k4-diam}(2). Similarly, for $r\ge3$ and every graph $G\in\mathcal T_t$ of order $n$, Lemma~\ref{lem:scol2-degen}, Lemma~\ref{lem:witness-tw}, Theorem~\ref{thm:ordinary}(1) and the treewidth bound therein, and Lemma~\ref{lem:batches} with $d=tr$ and $\Lambda=2t(r-1)+1$ give $\diam(R_k^r(G))\le 4(t(r-1)+1)(n^2+n)$ whenever $k\ge(t+1)r+1$. If also $k\ge \Lambda$, the bound improves to $4(n^2+n)$.

The treewidth bound $5$ of Lemma~\ref{lem:witness-tw} for $t=r=2$ is tight even for common witness systems. Starting with three mutually nonadjacent vertices $v_1,v_2,v_3$, join each pair $v_i,v_{i+1}$ by two paths $v_ix_iy_iv_{i+1}$ and $v_iz_iv_{i+1}$, where the indices are taken modulo $3$ and all internal vertices are distinct. Denote the resulting graph by $G$ (see Figure~\ref{fig:tw5-tight}). A tree decomposition of $G$ of width $2$ has central bag $\{v_1,v_2,v_3\}$, attached bags $\{v_i,v_{i+1},z_i\}$ and $\{v_i,v_{i+1},x_i\}$, and bag $\{v_{i+1},x_i,y_i\}$ attached to the latter. The color pairs
\[
\begin{aligned}
(\alpha(v_i),\beta(v_i))&=(i,i),& (\alpha(x_i),\beta(x_i))&=(4,5),\\
(\alpha(y_i),\beta(y_i))&=(5,4),& (\alpha(z_i),\beta(z_i))&=(4,4)
\end{aligned}
\]
define two proper $6$-colorings. The neighbors of each $v_i$ receive both colors $4$ and $5$, and every vertex of degree $2$ has neighbors of distinct colors. Thus both colorings are dynamic. The unique witness set at $v_i$ on which both colorings are injective is $\{x_i,y_{i-1}\}$. The witness sets at vertices of degree $2$ are their neighborhoods. The auxiliary graph of this common witness system contains the cliques $\{v_i,v_{i+1},x_i,y_i\}$ and edges $x_iy_{i-1}$. Delete the $z_i$ and contract $x_iy_{i-1}$ to $u_i$ for each $i$. The resulting cliques $\{v_i,v_{i+1},u_i,u_{i+1}\}$ cover all pairs of the six remaining vertices, giving a $K_6$ minor. Thus the auxiliary graph of this common witness system has treewidth $5$. Consequently, a common witness system whose auxiliary graph has treewidth at most $4$ need not exist. However, a quadratic diameter bound may still hold for $k=6$.

We next bound the degeneracy of witness auxiliary graphs in terms of the edge densities of minors of $G$. This gives stronger bounds for graphs of bounded genus and graphs excluding a complete minor.

\begin{lemma}\label{lem:minor-density}
Let $r\ge1$ be an integer and let $G$ be a graph. For every witness system $\mathcal W$ of $G$, every nonempty subset $S\subseteq V(G)$, and every real number $\sigma\ge0$, if every minor of $G$ of order $|S|$ has at most $\sigma$ edges, then $ e(Q_{\mathcal W}[S])\le r\sigma$. In particular, for every real number $\rho\ge0$, if every minor $H$ of $G$ satisfies $e(H)\le \rho\,n(H)$, then $\degen(Q_{\mathcal W})\le\lfloor2\rho r\rfloor$ for every witness system $\mathcal W$ of $G$.
\end{lemma}
\begin{proof}
Partition $E(Q_{\mathcal W}[S])$ into $E_0=E(G[S])$, the set $E_1$ of remaining edges generated by witness sets centered in $S$, and the set $E_2$ of all other edges. Put $t_v=|W_v\cap S|$ for each $v\in V(G)$. Since $t_v\le r$, we have
\[
 |E_1|\le\sum_{v\in S}\binom{t_v}{2}
 \le\frac{r-1}{2}\sum_{v\in S}t_v
 \le(r-1)|E_0|.
\]
For each $v\notin S$ with $t_v\ge2$, choose a vertex $z_v$ uniformly at random from $W_v\cap S$ and contract $vz_v$ onto $z_v$. Delete the remaining vertices outside $S$ and suppress loops and parallel edges. The resulting graph $H$ is a minor of $G$ with vertex set $S$ and contains $G[S]$. For each $xy\in E_2$, fix a vertex $v\notin S$ with $x,y\in W_v$. If $z_v\in\{x,y\}$, then $xy\in E(H)$, so the probability that $xy\in E(H)$ is at least $2/t_v\ge2/r$. By linearity of expectation,
\[
 |E_0|+\frac2r|E_2|\le\mathbb E[e(H)]\le \sigma.
\]
Consequently,
\[
 e(Q_{\mathcal W}[S])\le r|E_0|+\frac r2(\sigma-|E_0|)
 \le r\sigma,
\]
where the last inequality follows from $|E_0|\le\sigma$. The degeneracy bound follows by considering the average degree of every nonempty induced subgraph.
\end{proof}

For $h\ge4$, let $c_h$ be the supremum of $e(H)/n(H)$ over nonempty $K_h$-minor-free graphs $H$. By the results of Kostochka~\cite{Kostochka1984} and Thomason~\cite{Thomason2001}, $c_h=O(h\sqrt{\log h})$. Recall that the \emph{Euler genus} of a graph $G$ is the minimum value of $2-\chi(\mathbb{S})$ over all closed surfaces $\mathbb{S}$ in which $G$ embeds, where $\chi(\mathbb{S})$ denotes the Euler characteristic of $\mathbb{S}$. Thus every graph embeddable in the orientable surface of genus $g\ge0$ has Euler genus at most $2g$, and by Euler's formula every simple graph $H$ with $n(H)\ge3$ and Euler genus at most $\gamma\ge0$ has at most $3n(H)-6+3\gamma$ edges.

\begin{corollary}\label{cor:extensions}
Let $r\ge1$ be an integer.
\begin{enumerate}
\item[(1)] For the class $\mathcal G_g^{\mathrm{ori}}$ of graphs embeddable in the orientable surface of genus $g\ge0$, we have $m_r(\mathcal G_g^{\mathrm{ori}})\le6r+\max\{0,2g-3\}+2$.
\item[(2)] For the class $\mathcal G_\gamma^{\mathrm{Eul}}$ of graphs of Euler genus at most $\gamma\ge0$, we have $m_r(\mathcal G_\gamma^{\mathrm{Eul}})\le6r+\max\{0,\gamma-3\}+2$.
\item[(3)] For the class $\mathcal M(K_h)$ of $K_h$-minor-free graphs ($h\ge4$), we have
\[
 m_r(\mathcal M(K_h))\le \lfloor2c_hr\rfloor+2 = O(hr\sqrt{\log h}).
\]
\end{enumerate}
\end{corollary}
\begin{proof}
We first prove (2). Every minor $H$ of a graph of Euler genus at most $\gamma$ has Euler genus at most $\gamma$ and, if $n(H)\ge3$, has at most $3n(H)-6+3\gamma$ edges. By Lemma~\ref{lem:minor-density}, every witness auxiliary graph $Q_{\mathcal W}$ with parameter $r\ge1$ satisfies, for $S\subseteq V(G)$ with $|S|\ge3$,
\[
 \delta(Q_{\mathcal W}[S])\le\min\bigl\{|S|-1,\,6r+\frac{6r(\gamma-2)}{|S|}\bigr\}.
\]
If $|S|\le6r+1$ or $\gamma\le2$, this is at most $6r$. Otherwise it is strictly less than $6r+\gamma-2$, and hence at most $6r+\gamma-3$. Thus $Q_{\mathcal W}$ is $(6r+\max\{0,\gamma-3\})$-degenerate, since the bound also holds for $|S|\le2$. Assertion (1) follows from (2) with $\gamma=2g$.

For (3), Lemma~\ref{lem:minor-density} gives the degeneracy bound $\lfloor2c_hr\rfloor$ for every $r\ge1$. The asserted connectivity bounds in~(1)--(3) now follow directly from Proposition~\ref{prop:conn}.
\end{proof}

Note that Corollary~\ref{cor:extensions}(3) significantly improves on the explicit $O(h^2 r)$ bound $m_r(\mathcal M(K_h))\le\bigl(5\binom{h-1}{2}-1\bigr)r+2$ obtained directly by combining Theorem~\ref{thm:scol2}(1) with $\scol_2(G)\le5\binom{h-1}{2}$~\cite{VanDenHeuvelEtAl2017}.

For each class in Corollary~\ref{cor:extensions}, let $\tilde{d}_r$ denote the corresponding degeneracy bound in its proof. Applying Theorem~\ref{thm:ordinary} directly for $r=1$, and together with Proposition~\ref{prop:witness}(3) and Lemma~\ref{lem:overlap} for $r=2$, gives the polynomial, quadratic, and linear diameter bounds of Theorem~\ref{thm:scol2} with $d=\tilde{d}_r$. For $r\ge3$, taking $\Lambda=\tilde{d}_{2r-2}+1$ in Lemma~\ref{lem:batches} gives the polynomial and quadratic diameter bounds of Theorem~\ref{thm:scol2}(1) and~(2) with $d=\tilde{d}_r$. Since $\Lambda\le2\tilde{d}_r+2$, the linear diameter bound in Theorem~\ref{thm:scol2}(3) also holds with $d=\tilde{d}_r$.

\section{Concluding Remarks and Open Problems}\label{sec:open}

Theorems~\ref{thm:trees-forests} and~\ref{thm:unicyclic} determine the exact color thresholds for connectivity and linear diameter for forests when $r\ge1$ and for cycles and unicyclic graphs when $r\ge2$. For forests, the linear-diameter threshold exceeds the connectivity threshold by one color when $r\in\{1,2\}$, as follows from the quadratic lower bounds for paths in~\cite{BonamyJohnsonLignosPatelPaulusma2014} and Proposition~\ref{prop:path-lower}. The two thresholds coincide for forests when $r\ge3$ and for unicyclic graphs when $r\ge2$. Theorems~\ref{thm:scol2} and~\ref{thm:treewidth-k4} extend the witness method to more general sparse graph classes and determine the connectivity threshold for $K_4$-minor-free graphs either exactly or up to one color, while Corollaries~\ref{cor:k4-diam}, \ref{cor:dynamic-tw}, and~\ref{cor:extensions} sharpen the corresponding bounds for $\mathcal{K}$, graphs of bounded treewidth, graphs of bounded genus, and $K_h$-minor-free graphs.

Several natural problems remain open:
\begin{enumerate}
\item[(1)] Does $m_r(\mathcal{K}) = \chi_r(\mathcal{K}) + 1 = \lfloor 3r/2 \rfloor + 2$ hold for every odd $r\ge5$? As shown after Lemma~\ref{lem:k4-degen}, the uniform degeneracy bound $d_r = \lfloor 3r/2 \rfloor + 1$ for witness auxiliary graphs is sharp when $r$ is odd. Closing the remaining one-color gap may therefore require a more careful choice of witness systems or methods other than degeneracy bounds. More generally, every graph class $\mathcal F$ of bounded expansion, including the class $\mathcal P$ of planar graphs, has bounded $\scol_2$ (see, e.g.,~\cite{GroheEtAl2018,GoetzeUeckerdt2026}), so Theorem~\ref{thm:scol2}(1) yields $m_r(\mathcal F) \le (\scol_2(\mathcal F)-1)r + 2$, where $\scol_2(\mathcal F) = \sup_{G\in\mathcal F}\scol_2(G)$. For planar graphs, $\scol_2(\mathcal P)\le8$~\cite{DvorakKabelaKaiser2018}, so Theorem~\ref{thm:scol2}(1) yields $m_r(\mathcal P)\le7r+2$, while Corollary~\ref{cor:extensions}(1) gives $m_r(\mathcal P)\le6r+2$. Because Lemma~\ref{lem:scol2-degen} tracks preceding neighbors separately from the rest of the strong $2$-reach, combining it with Proposition~\ref{prop:conn} and an ordering $L$ from~\cite{KiersteadMoharSpacapanYangZhu2009} in which every vertex $x$ has at most $5$ preceding neighbors and $|\SReach_2[G,L,x]|\le9$ yields $m_r(\mathcal P)\le5r+5$ for all $r\ge1$, which improves on $6r+2$ for $r\ge4$. Can the coefficient of $r$ be reduced substantially below $5$ for planar graphs, or below $t$ for $\mathcal{T}_t$ with $t\ge3$?

\item[(2)] For every $G\in\mathcal{K}$ of order $n$, does $\diam(R_6^2(G))=O(n^2)$ hold? Can the linear-diameter threshold $k\ge10$ for $R_k^2(G)$ in Corollary~\ref{cor:k4-diam}(3) be lowered to $k\ge k_0$ for some $k_0\in\{6,7,8,9\}$ (in particular, does $\diam(R_k^2(G))=O(n)$ hold for every $k\ge6$ or $k\ge7$)? More generally, for $G\in\mathcal{K}$ with $r\ge3$, can one obtain a polynomial diameter bound at $k=d_r+2$ whose degree is independent of $r$, and can the linear-diameter threshold $2d_r+2$ be lowered? Analogously, for $G\in\mathcal{T}_t$ with $t\ge3$ and $r\ge2$, can one obtain a polynomial diameter bound at $k=tr+2$ whose degree is independent of $t$ and $r$, and can the linear-diameter threshold $2tr+2$ be lowered?
\end{enumerate}

\vspace{2mm}\noindent{\bf Conflict of interest} The authors have not disclosed any competing interests.

\vspace{2mm}\noindent{\bf Data availability statement} My manuscript has no associated data.

\vspace{2mm}
\noindent {\bf Declaration of generative AI use}

\vspace{2mm} The authors used ChatGPT (OpenAI) to assist in developing the mathematical arguments and in drafting and editing the manuscript. The authors are responsible for the content of the manuscript.

\end{document}